\documentclass[preprint,11pt]{elsarticle}
\usepackage[svgnames]{xcolor}
\usepackage{hyperref}
\hypersetup{colorlinks=true}
\AtBeginDocument{\hypersetup{linkcolor=FireBrick, citecolor=FireBrick, urlcolor=Navy}}
\usepackage[left=.75in,right=.75in,top=1in,bottom=1in]{geometry}
\usepackage{microtype}
\usepackage{graphicx}
\usepackage{moreverb,multirow}
\usepackage{enumitem}
\usepackage{amssymb}
\usepackage{amsmath}
\usepackage{upgreek}

\usepackage[hypcap]{caption}
\usepackage{multicol}
\usepackage{morefloats}
\usepackage{booktabs,tabularx}
\usepackage{soul}
\usepackage[normalem]{ulem}
\usepackage{amsthm,float}
\usepackage{placeins}
\usepackage{subcaption}
\usepackage{cleveref}
\usepackage[absolute,overlay]{textpos}
\usepackage{tikz,pgfplots}
\pgfplotsset{compat=1.15}
\usetikzlibrary{positioning, calc}
\usepackage{makecell}

\usepackage{epstopdf}
\usepackage{etoolbox}
\newcolumntype{L}{>{$} l < {$}}
\newcolumntype{C}{>{$} c < {$}}

\usepackage{algorithm, algpseudocode}
\theoremstyle{plain}
\newtheorem{theorem}{Theorem}[section]
\newtheorem{proposition}[theorem]{Proposition}
\newtheorem{lemma}[theorem]{Lemma}
\newtheorem{corollary}[theorem]{Corollary}
\theoremstyle{remark}
\newtheorem{remark}{Remark}[section]
\theoremstyle{definition}

\theoremstyle{remark}
\newtheorem{example}{Test}
\numberwithin{equation}{section}

\usepackage{bm}
\newcommand{\bexp}{\operatorname{\mathbf{exp}}}
\journal{}
\providecommand{\dFK}{\delta_{\mathrm{FK}}}

\newif\ifauthormarks
\authormarkstrue
\definecolor{myred}{rgb}{0.79, 0.0, 0.09}
\definecolor{mygreen}{rgb}{0, 0.32, 0}
\ifauthormarks
  \definecolor{myblue}{rgb}{0.21, 0.34, 0.74}
  \colorlet{darkgreen}{ForestGreen}

  \newcommand{\mpdel}[1]{\sout{#1}}
  \newcommand{\mpnote}[1]{\footnote{\color{myblue}#1}}
  \DeclareRobustCommand{\mpbracket}[1]{{\color{myblue}[#1]}}
\else
  \colorlet{myblue}{black}
  \colorlet{darkgreen}{black}

  \newcommand{\mpdel}[1]{}
  \newcommand{\mpnote}[1]{}
  \DeclareRobustCommand{\mpbracket}[1]{}
\fi

\usepackage{orcidlink}
\usepackage{cancel}

\begin{document}
\begin{frontmatter}
\title{\textbf{Structure-preserving approximations of a combustion model with finite-time blow-up}}

\author[unina,cnr]{\orcidlink{0000-0002-1869-945X} Mario Pezzella}
\ead{mario.pezzella@unina.it, mario.pezzella@cnr.it}

\author[label 1]{\orcidlink{0000-0002-9127-7173} Yusuf Olatunji Tijani}
\ead{yusuf.tijani@wits.ac.za, olodyusuf@gmail.com}

\address[unina]{Department of Mathematics and Applications ``Renato Caccioppoli'', University of Naples Federico~II, Via Cintia, 80126 Naples, Italy}
\address[cnr]{Institute for Applied Mathematics ``Mauro Picone'', National Research Council of Italy, Via P.~Castellino 111, 80131 Naples, Italy}
\address[label 1]{School of Computer Science and Applied Mathematics, University of the Witwatersrand, Private Bag 3, Braamfontein, Johannesburg 2050, South Africa}

\begin{abstract}
In this work, we develop and analyse two structure-preserving numerical schemes for the Frank-Kamenetskii equation, a semilinear heat equation with an exponential source term arising in thermal ignition models and whose solutions may blow up in finite time. The first is a Strang splitting scheme in which the value of the reaction term at zero is incorporated into the diffusion subproblem, so that both subflows can be integrated exactly and the reaction flow is compatible with homogeneous Dirichlet boundary conditions. We prove that the scheme preserves positivity and satisfies a discrete comparison principle for every mesh ratio, provided the reaction substeps remain well defined. Moreover, it satisfies a discrete a priori bound that closely approximates the reaction-based bound, and converges at second order in the maximum norm, uniformly with respect to the mesh ratio. The second is a compact nonstandard finite difference scheme that combines the exact integration of the reaction equation with a fourth-order compact discretisation of the diffusion operator. It requires only one tridiagonal solve per time step, exactly reproduces spatially homogeneous solutions, and has discrete equilibria independent of the time step. Under parabolic mesh scaling, it achieves fourth-order convergence in space, while positivity is guaranteed only within a suitable mesh-ratio window. Both schemes provide computable stopping criteria and estimates of the numerical blow-up time. Numerical experiments illustrate their convergence and structure-preserving properties.
\end{abstract}
\end{frontmatter}

\section{Introduction}
Reaction-diffusion partial differential equations (PDEs) describe the evolution of systems governed by the interplay between diffusion and reaction mechanisms. In this work, we consider PDEs of the form
\begin{equation} \label{I1}
    \dfrac{\partial u}{\partial t}(\bm{x},t) = F(u(\bm{x},t))\nabla^{2} u(\bm{x},t) + \delta e^{h(u(\bm{x},t))}, \quad \bm{x}\in \Omega, \quad t \in [0, \infty)
\end{equation}
that, for $F(u) = 1$ and $h(u) = u$, reduces to the Frank-Kamenetskii equation, which arises in the mathematical modelling of thermal ignition and combustion \cite{FrankKamenetskii1955}. The exponential source term in \eqref{I1} induces strong nonlinearities and potential finite-time blow-up, which demand high-accuracy numerical integration. However, despite the extensive research devoted to this equation, the design of reliable numerical schemes remains challenging, as accuracy must be balanced against the preservation of the qualitative properties of the underlying dynamics \cite{WoolwayEtAl2020,HarleyMomoniatNordstrom2025}.

Several numerical approximations have been proposed for the Frank-Kamenetskii PDE. In \cite{Harley2010}, Harley solved its radially symmetric form by means of the hopscotch method.  The convergence of transient solutions towards steady states was investigated by Woolway \textit{et al.} \cite{WoolwayEtAl2020}, who employed a Crank--Nicolson-type implicit scheme with fourth-order spatial discretisation and a Newton--Raphson iteration for the source term. More recently, Harley \textit{et al.} \cite{HarleyMomoniatNordstrom2025} developed a stable and conservative hybrid scheme combining Galerkin and finite difference methods within the summation-by-parts framework. The steady form of \eqref{I1}, known as the Bratu problem, has also been treated with spectral collocation methods \cite{Boyd2011}.  Numerical integrators for problems with finite-time blow-up have received considerable attention, as well. Nakagawa \cite{Nakagawa1976} introduced a finite difference discretisation with variable time step, while Abia \textit{et al.} \cite{AbiaLopezMarcosMartinez1998} and Cho \cite{Cho2013} studied the convergence of numerical blow-up times. Moving mesh schemes were developed by Budd \textit{et al.} \cite{BuddHuangRussell1996}, while the B-methods, based on the variation-of-constants formula, were devised in \cite{BeckGanderKwok2015}. Differential and nonlocal transformations were considered by Polyanin and Shingareva \cite{PolyaninShingareva2018}, while adaptive approaches based on a posteriori error bounds were developed in \cite{KyzaMetcalfe2020,MetcalfeWihler2022}. Despite the  aforementioned advances, even well-established numerical schemes may require nonlinear solvers at each time step or impose stepsize restrictions to ensure stability and positivity preservation. These limitations motivate the development of efficient and accurate structure-preserving schemes, in which the preservation of the qualitative properties of the underlying dynamics is a central design principle. In this context, Nonstandard Finite Difference (NSFD) discretisations and splitting methods are particularly well suited to this purpose. 

The NSFD methodology, developed by Mickens \cite{Mickens2020,Mickens2007}, relies on non-trivial denominator functions in the discrete derivatives and nonlocal approximations of nonlinear terms. These construction principles are intended to ensure the dynamic consistency \cite{AnguelovLubuma2001} of the resulting schemes, that is, the preservation of essential properties of the continuous model, such as positivity, boundedness, monotonicity, and fixed points. For a comprehensive review on this topic, we refer the reader to the work of Patidar \cite{Patidar2016}. NSFD schemes have been applied to a variety of reaction-diffusion and related models. Chen-Charpentier and Kojouharov \cite{ChenCharpentierKojouharov2013} proposed an unconditionally positivity-preserving scheme for advection-diffusion-reaction equations. Tijani \textit{et al.} \cite{TijaniAppaduAderogba2021} and Tijani and Appadu \cite{TijaniAppadu2022} developed NSFD schemes for biofilm growth and decay, and for biofilm formation on medical implants modelled by the Allen--Cahn equation, respectively. Conte \textit{et al.} \cite{ContePaganoPaternoster2023} designed NSFD methods for a vegetation reaction-diffusion model, while Messina \textit{et al.} \cite{MessinaPezzellaVecchio2022,MessinaPezzellaVecchio2023} developed nonstandard and nonlocal discretisations for epidemic models. A large part of the NSFD literature concerns first-order schemes but the challenging development of higher-order methods has received increasing attention in recent years. Kojouharov \textit{et al.} \cite{KojouharovEtAl2021} introduced a second-order modified nonstandard theta method for one-dimensional autonomous differential equations, followed by an extension to $n$-dimensional autonomous systems \cite{AlalharethEtAl2025}. Hoang \cite{Hoang2023a,Hoang2025} developed second- and higher-order NSFD methods that preserve the dynamical properties of population models and one-dimensional dynamical systems. Pezzella \cite{Pezzella2025} proposed high-order positivity-preserving methods, including NSFD schemes, for a nonlocal photochemical model. In a separate contribution, a second-order geometric integrator preserving the probability simplex was constructed using a nonstandard rational approximation \cite{Pezzella_replicator}. These contributions concern ordinary differential and integro-differential equations. Extending such methods to parabolic PDEs with finite-time blow-up, such as \eqref{I1}, raises additional challenges.

Another approach well suited to the Frank--Kamenetskii equation is operator splitting, which decomposes the evolution problem into simpler subproblems that are solved separately and then combined \cite{Strang1968,hundsdorfer2003}. Hansen \textit{et al.} \cite{HansenKramerOstermann2012} established second-order convergence and positivity preservation of Strang splitting for a class of semilinear parabolic problems under suitable assumptions. In the presence of boundary conditions, however, boundary-induced order reduction may occur, and correction strategies were proposed by Einkemmer and Ostermann \cite{einkemmer2015} and by Bertoli and Vilmart \cite{BertoliVilmart2020}. Operator splitting has also been investigated in combustion applications, where the accurate reproduction of ignition and extinction phenomena is particularly important. Ren and Pope \cite{RenPope2008} developed second-order splitting schemes for reactive systems, while Speth \textit{et al.} \cite{SpethEtAl2013} introduced balanced splitting to eliminate steady-state errors associated with conventional splitting schemes. Lu \textit{et al.} \cite{LuEtAl2017} showed that splitting errors can lead to unphysical ignition or extinction in near-limit flame simulations. More recently, B{\"o}senhofer \cite{Bosenhofer2023} analysed and evaluated steady-state-preserving splitting schemes. In addition, operator splitting has been combined with structure-preserving spatial discretisations. Khayrullaev and Kov{\'a}cs \cite{KhayrullaevKovacs2025} developed unconditionally dynamically consistent splitting methods for a reaction-diffusion equation of Huxley's type, while Kuang \textit{et al.} \cite{KuangXieFu2025} constructed high-order compact difference schemes based on Strang splitting for nonlinear convection-diffusion equations.

Motivated by these considerations, we introduce two structure-preserving numerical methods for the one-dimensional Frank--Kamenetskii equation. The first is a structure-preserving Strang splitting (SPSS) scheme in which both the reaction and diffusion subproblems are integrated exactly. The resulting method preserves positivity for arbitrary mesh ratios, provided that the reaction substeps remain well defined. The second is a compact NSFD scheme that combines the exact integration of the reaction dynamics with a fourth-order compact discretisation of the diffusion operator. The proposed methods are analysed in terms of their ability to preserve the qualitative properties of the continuous model, and their numerical performance is compared with respect to accuracy and computational cost.

The manuscript is organised as follows. \Cref{sec:model} introduces the semilinear parabolic equation and describes its main dynamical properties. \Cref{sec:splitting} presents the formulation of the SPSS scheme, whose theoretical properties are established in \Cref{sec:properties}. \Cref{NSFD} introduces the compact NSFD scheme and analyses its dynamical properties and blow-up detection criteria. \Cref{sec5b} reports the numerical experiments, which assess the theoretical results and compare the two schemes. Finally, \Cref{sec6} summarises the main findings and draws some conclusions.

\section{Model problem and notation}
\label{sec:model}

In this work, we consider the one-dimensional semilinear parabolic PDE
\begin{equation}
  \label{eq:pde}
  \frac{\partial u}{\partial t}(x,t)
  = \frac{\partial^2 u}{\partial x^2}(x,t)
  + \delta\, e^{u(x,t)},
  \qquad (x,t) \in (a,b) \times (0, T^*),
\end{equation}
where $u(x,t)$ denotes the dimensionless temperature rise above the ambient temperature and $\delta > 0$ is the Frank-Kamenetskii parameter, which measures the ratio between the rate of heat generation by the reaction and the rate of heat loss by conduction \cite{FrankKamenetskii1955}. We supplement the PDE \eqref{eq:pde} with the initial and Dirichlet boundary conditions
\begin{align}
  u(x,0) &= u_0(x), \qquad x \in [a,b],
  \label{eq:ic} \\
  u(a,t) &= g_a(t), \quad u(b,t) = g_b(t), \qquad t \in [0, T^*),
  \label{eq:bc}
\end{align}
with $u_0 \in C([a,b])$ non-negative initial datum and $g_a(t)$, $g_b(t)$ non-negative continuous boundary data. Here, $T^* \in (0,+\infty]$ denotes the \emph{blow-up time} of the solution, defined as
\begin{equation*}
  T^* = \sup\Big\{\, t > 0 \;:\; u \text{ is bounded on } [a,b] \times [0,t) \,\Big\}.
\end{equation*}
It is well known (see, for instance, \cite{fujita1966,levine1973}) that, for sufficiently large initial data or sufficiently large $\delta$, the solution of \eqref{eq:pde}--\eqref{eq:bc} blows up in finite time, in the sense that $T^* < +\infty$ and $\|u(\cdot,t)\|_{L^\infty(a,b)} \to +\infty$ as $t \to T^*$, which describes thermal ignition.

The solution of \eqref{eq:pde}--\eqref{eq:bc} satisfies the following structural properties (see, for instance, \cite{FrankKamenetskii1955}).
\begin{enumerate}[label=\textbf{(P\arabic*)}, ref=P\arabic*, leftmargin=3em, itemsep=3pt]
  \item \label{P:pos} \emph{Positivity.} Since $\delta > 0$ and the data are non-negative, $u(x,t) \geq 0$ for all $(x,t) \in [a,b] \times [0,T^*)$. Moreover, since the source term is not smaller than $\delta$, $u(x,t) > 0$ for all $(x,t) \in (a,b) \times (0,T^*)$.
  \item \label{P:mono} \emph{Monotonicity.} If $u$ and $v$ are two solutions with $u_0 \leq v_0$ and with boundary data ordered in the same way, then $u \leq v$ on their common interval of existence. For $u_0 = 0$ and homogeneous boundary data, this comparison principle applied to $u(\cdot,t)$ and $u(\cdot,t+h)$, with $h > 0$, implies that $u$ is non-decreasing in time, since $u(\cdot,h) \geq 0 = u_0$.
  \item \label{P:react} \emph{Reaction limit and a priori bound.} Spatially homogeneous solutions solve the ordinary differential equation $w'(t) = \delta\,e^{w(t)}$ and, for $w(0) = w_0$, are given by $w(t) = \Phi_R^t(w_0)$, with
        \begin{equation}
          \label{ns:odesol}
          \Phi_R^t(w_0) = -\ln\!\big( e^{-w_0} - \delta t \big),
          \qquad 0 \leq t < \frac{e^{-w_0}}{\delta}.
        \end{equation}
        By the comparison principle (\ref{P:mono}), if $u_0 \leq M$ and $g_a(t), g_b(t) \leq -\ln(e^{-M} - \delta t)$, then $T^* \geq e^{-M}/\delta$ and $u(x,t) \leq -\ln(e^{-M} - \delta t)$ for $x \in [a,b]$ and $0 \leq t < e^{-M}/\delta$.
  \item \label{P:eq} \emph{Equilibria and criticality.} For time-independent boundary data, the steady states of \eqref{eq:pde} solve the Bratu--Gelfand problem $u'' + \delta\,e^{u} = 0$. For homogeneous Dirichlet data, there exists a critical value $\dFK$, the critical Frank-Kamenetskii parameter, such that two steady states exist for $0 < \delta < \dFK$, exactly one for $\delta = \dFK$ and none for $\delta > \dFK$. Explicitly, $\dFK = 8(\vartheta^2-1)/(b-a)^2$, where $\vartheta > 0$ is the solution of $\vartheta \tanh(\vartheta) = 1$.
\end{enumerate}
From a physical standpoint, (\ref{P:pos}) expresses the non-attainability of temperatures below the ambient one. Property (\ref{P:mono}) ensures that the temperature increases with the initial data and that heating occurs from ambient conditions. Property (\ref{P:react}) describes the adiabatic heating dynamics through \eqref{ns:odesol} and yields a lower bound for the ignition time. Finally, (\ref{P:eq}) identifies $\dFK$ as the critical threshold beyond which heat conduction to the walls cannot offset the reaction heat. These considerations motivate the development of accurate numerical schemes that preserve selected properties among (\ref{P:pos})--(\ref{P:eq}), with particular emphasis on positivity (\ref{P:pos}) and monotonicity (\ref{P:mono}), while relaxing the stepsize restrictions inherent to classical schemes.

\section{A structure-preserving Strang splitting scheme with exact sub-flows}
\label{sec:splitting}

In this section, we develop an operator-splitting integrator for \eqref{eq:pde}--\eqref{eq:bc} under homogeneous boundary conditions $g_a = g_b = 0$. Starting from a finite difference approximation of the spatial derivatives, we split the resulting semi-discrete system into diffusion and reaction components, whose associated sub-problems admit closed-form solutions.
The corresponding flows are then composed according to Strang's method, yielding the \emph{structure-preserving Strang splitting} (SPSS) scheme reported in Algorithm~\ref{alg:strang}.

Let $N \in \mathbb{N}$ denote the number of interior grid points and consider the uniform mesh
\begin{equation*}
  x_i = a + i\,\Delta x, \qquad i = 0, \ldots, N+1,
  \qquad \text{with} \qquad \Delta x = \frac{b-a}{N+1}.
\end{equation*}
Discretising the second spatial derivative by second-order centred finite differences yields the semi-discrete system
\begin{equation}
  \label{eq:semidiscrete}
  \bm{u}'(t) = A\,\bm{u}(t) + \delta\,\bexp(\bm{u}(t)),
  \qquad \bm{u}(0) = [u_0(x_1), \ldots, u_0(x_N)]^\top,
\end{equation}
where $\bm{u}(t) \in \mathbb{R}^N$ collects the approximations to $u(x_i,t)$, $i = 1, \ldots, N$, and
\begin{equation}
  \label{eq:matrix_A}
  A = \frac{1}{\Delta x^2}
  \begin{bmatrix}
    -2 & 1 & & \\
    1 & -2 & \ddots & \\
    & \ddots & \ddots & 1 \\
    & & 1 & -2
  \end{bmatrix} \in \mathbb{R}^{N \times N},
  \qquad
  \bexp(\bm{u}(t)) = [e^{u_1(t)}, \ldots, e^{u_N(t)}]^\top
\end{equation}
denote the discrete Dirichlet Laplacian and the componentwise exponential, respectively.

The right-hand side of \eqref{eq:semidiscrete} is the sum of a linear diffusion term and a non-linear reaction term, a structure that inherently suggests the use of splitting approaches. However, at the PDE level, the flow of the reaction term alone does not preserve homogeneous Dirichlet data, since its vector field takes the non-zero value $\delta$ wherever $u=0$. Such boundary incompatibilities are known to cause order reduction in splitting methods when the mesh ratio $r = \Delta t/\Delta x^2$ is large (see \cite{hundsdorfer2003,einkemmer2015}). Following the approach proposed in \cite{einkemmer2015}, we then rewrite the semi-discrete problem \eqref{eq:semidiscrete} as
\begin{equation}
  \label{eq:decomposition}
  \bm{u}'(t) = \big( A\,\bm{u}(t) + \delta\,\bm{1} \big) + \delta\,\big( \bexp(\bm{u}(t)) - \bm{1} \big),
\end{equation}
where $\bm{1} = [1, \ldots, 1]^\top \in \mathbb{R}^N$. The modified reaction term $\delta(e^u-1)$ vanishes wherever $u=0$, and is therefore compatible with the homogeneous Dirichlet conditions.

The decomposition \eqref{eq:decomposition} defines two sub-problems, which provide the building blocks of the SPSS scheme. Given $\bm{w}^0 \in \mathbb{R}^N$, $\widetilde{\bm{w}}^0 = [\widetilde{w}_1^0, \ldots, \widetilde{w}_N^0]^\top \in \mathbb{R}^N$ and $\tau \geq 0$, we denote by $\bm{\Phi}_D^{\tau}(\bm{w}^0)$ and $\widetilde{\bm{\Phi}}_R^{\tau}(\widetilde{\bm{w}}^0)$ the values at time $\tau$ of the solutions to
\begin{equation}
  \label{eq:subD}
  \bm{w}'(\tau) = A\,\bm{w}(\tau) + \delta\,\bm{1},
  \qquad \bm{w}(0) = \bm{w}^0,
\end{equation}
and
\begin{equation}
  \label{eq:subR}
  \widetilde{w}_i'(\tau) = \delta\,\big( e^{\widetilde{w}_i(\tau)} - 1 \big),
  \qquad \widetilde{w}_i(0) = \widetilde{w}_i^0, \qquad i = 1, \ldots, N,
\end{equation}
respectively. For a given temporal stepsize $\Delta t > 0$, let $t^n = n\,\Delta t$ and denote by $\bm{u}^n = [u_1^n, \ldots, u_N^n]^\top \in \mathbb{R}^N$ the numerical solution at time $t^n$, with $u_i^n \approx u(x_i,t^n)$. Starting from $\bm{u}^0 = \bm{u}(0)$, we define the SPSS update from $t^n$ to $t^{n+1}$ by the Strang splitting \cite{Strang1968}, as follows
\begin{equation}
  \label{eq:strang}
  \bm{u}^{n+1} = \bm{\Phi}^{\Delta t}(\bm{u}^n),
  \qquad
  \bm{\Phi}^{\Delta t}
  = \widetilde{\bm{\Phi}}_R^{\Delta t/2}
    \circ \bm{\Phi}_D^{\Delta t}
    \circ \widetilde{\bm{\Phi}}_R^{\Delta t/2},
  \qquad n \geq 0.
\end{equation}

We first consider the reaction sub-problem \eqref{eq:subR}. Since its equations are decoupled, the corresponding flow $\widetilde{\bm{\Phi}}_R^\tau$ acts componentwise. For each $i = 1, \ldots, N$, the change of variable $y_i = 1 - e^{-\widetilde{w}_i}$ turns the $i$-th equation in \eqref{eq:subR} into the linear equation $y_i' = \delta\,y_i$, which yields $y_i(\tau) = (1 - e^{-\widetilde{w}_i^0})\,e^{\delta\tau}$ and hence $\widetilde{w}_i(\tau) = -\ln(1 - y_i(\tau))$. Therefore,
\begin{equation}
  \label{eq:exact_R}
  \widetilde{\bm{\Phi}}_R^{\tau}(\widetilde{\bm{w}}^0)
  = [\widetilde{\Phi}_R^{\tau}(\widetilde{w}_1^0), \ldots,
     \widetilde{\Phi}_R^{\tau}(\widetilde{w}_N^0)]^\top,
  \qquad
  \widetilde{\Phi}_R^{\tau}(\widetilde{w}_i^0)
  = -\ln\!\left(1-(1-e^{-\widetilde{w}_i^0})e^{\delta\tau}\right),
\end{equation}
for all $\tau \geq 0$ such that $(1-e^{-\widetilde{w}_i^0})e^{\delta\tau} < 1$ for $i = 1, \ldots, N$.
The scalar flow $\widetilde{\Phi}_R^{\tau}$ is increasing with respect to $\widetilde{w}_i^0$ and leaves $\widetilde{w}_i^0 = 0$ invariant. Moreover, for $\widetilde{w}_i^0 > 0$, it increases with time and diverges at the finite blow-up time
\begin{equation*}
  \tau_R^*(\widetilde{w}_i^0) = -\frac{1}{\delta}\ln(1-e^{-\widetilde{w}_i^0}).
\end{equation*}

We now consider the diffusion sub-problem \eqref{eq:subD}, which is a linear system with constant coefficients. Its stationary solution is the vector $\bm{s}=[s_1,\dots,s_N]^\top\in\mathbb{R}^N$ with entries
\begin{equation}
  \label{eq:steady}
  s_i = \frac{\delta}{2}(x_i-a)(b-x_i),
  \qquad i=1,\ldots,N.
\end{equation}
Furthermore, $s_i = \mathsf{s}(x_i)$ where $\mathsf{s}(x) = \frac{\delta}{2}(x-a)(b-x)$ is a quadratic polynomial with $\mathsf{s}'' = -\delta$ that vanishes at $x=a$ and $x=b.$ As a result, since the second-order centred difference is exact on quadratic polynomials, the equality $A\bm{s}=-\delta\bm{1}$ holds true. The corresponding flow is therefore
\begin{equation}
  \label{eq:exact_D}
  \bm{\Phi}_D^{\tau}(\bm{w}^0)
  = \bm{s} + e^{\tau A}(\bm{w}^0-\bm{s}).
\end{equation}
The exact representation \eqref{eq:exact_D} avoids the limitations in accuracy and positivity associated with time discretisations of the diffusion sub-problem. In particular, backward Euler preserves positivity for every stepsize but is only first-order accurate, whereas the second-order Crank--Nicolson method preserves it only under a restriction on the mesh ratio $r$. The exact diffusion flow is free from both limitations.

The following result, based on the classical theory of non-negative matrices (see, for instance, \cite{berman1979}), establishes the structural properties of the diffusion sub-flow \eqref{eq:exact_D}. From now on, we denote by $\|\cdot\|_\infty$ both the maximum norm on $\mathbb{R}^N$, which is the largest absolute value of the entries of a vector, and the induced matrix norm on $\mathbb{R}^{N\times N}$. Furthermore, inequalities involving vectors are understood componentwise.

\begin{proposition}
  \label{prop:metzler}
  Let $A \in \mathbb{R}^{N \times N}$ be the discrete Dirichlet Laplacian in \eqref{eq:matrix_A}. Then, for all $\tau \geq 0$ and $\Delta x > 0$, the entries of the matrix exponential $e^{\tau A}$ are non-negative and
  \begin{equation}
    \label{eq:contraction}
    \|e^{\tau A}\|_\infty \leq 1.
  \end{equation}
  Moreover, the diffusion sub-flow \eqref{eq:exact_D} satisfies the bounds
  \begin{equation}
    \label{eq:source_bound}
    \bm{0} \leq \bm{\Phi}_D^{\tau}(\bm{w}^0) - e^{\tau A}\,\bm{w}^0 \leq \delta\tau\,\bm{1},
    \qquad \text{for any} \ \ \bm{w}^0 \in \mathbb{R}^N.
  \end{equation}
\end{proposition}
\begin{proof}
  The first two properties follow from the sign pattern of $A$. Let $I \in \mathbb{R}^{N \times N}$ be the identity matrix. The entries of $A + 2\Delta x^{-2} I$ are non-negative, and so are those of its exponential series. The first claim then directly follows from the identity
  \begin{equation*}
    e^{\tau A} = e^{-2\tau/\Delta x^2}\, e^{\tau (A + 2\Delta x^{-2} I)}.
  \end{equation*}
  Moreover, the row sums of $A$ are non-positive, so that $A\bm 1\leq\bm 0$ and
  \begin{equation*}
    \frac{d}{d\tau}\big( e^{\tau A}\,\bm{1} \big) = e^{\tau A} \, A\bm{1} \leq \bm{0}.
  \end{equation*}
  Consequently, $\bm{0} \leq e^{\tau A}\,\bm{1} \leq \bm{1}$, where the lower bound follows from the non-negativity of $e^{\tau A}$. Since the infinity norm of a non-negative matrix equals its largest row sum, we obtain \eqref{eq:contraction}. Finally, from \eqref{eq:exact_D} and $A\,\bm{s} = -\delta\,\bm{1}$, we get
  \begin{equation*}
    \bm{\Phi}_D^{\tau}(\bm{w}^0) - e^{\tau A}\,\bm{w}^0
    = \big( I - e^{\tau A} \big)\,\bm{s}
    = -\int_0^{\tau} e^{\sigma A} A\,\bm{s}\, d\sigma
    = \delta \int_0^{\tau} e^{\sigma A}\,\bm{1}\, d\sigma,
  \end{equation*}
  and \eqref{eq:source_bound} follows from the bounds on $e^{\sigma A}\,\bm{1}$.
\end{proof}

The spectral properties of the discrete Laplacian in \eqref{eq:matrix_A} provide an efficient way to compute the diffusion sub-flow. Specifically, $A$ admits the spectral decomposition $A = V \Lambda V^\top$, with 
\begin{equation}
  \label{eq:eigdecomp}
  \Lambda = \mathrm{diag}([\lambda_1, \ldots, \lambda_N]),
  \qquad
  \lambda_k = -\frac{4}{\Delta x^2}\sin^2\!\left( \frac{k\pi}{2(N+1)} \right),
  \qquad
  V_{jk} = \sqrt{\frac{2}{N+1}}\,\sin\!\left( \frac{jk\pi}{N+1} \right),
\end{equation}
for $j, k = 1, \ldots, N$. Here, $V \in \mathbb{R}^{N \times N}$ is an orthogonal matrix representing the discrete sine transform of type~I (see \cite{strang1999}). As a result,
\begin{equation}
  \label{eq:expm_dst}
  \bm{\Phi}_D^{\tau}(\bm{w}^0)
  = \bm{s} + V\,\mathrm{diag}([e^{\tau \lambda_1}, \ldots, e^{\tau \lambda_N}])\,V^\top (\bm{w}^0 - \bm{s}),
\end{equation}
which is computed in $\mathcal{O}(N \ln(N))$ operations by means of the fast Fourier transform.

In terms of the intermediate stages $\bm{u}^{*}$ and $\bm{u}^{**}$ in $\mathbb{R}^N$, one step of the SPSS scheme \eqref{eq:strang} reads
\begin{align}
  u_i^{*} &= -\ln\!\left( 1 - \big( 1 - e^{-u_i^n} \big)\,e^{\delta\Delta t/2} \right), & i &= 1, \ldots, N,
  \label{eq:step1} \\
  \bm{u}^{**} &= \bm{s} + e^{\Delta t A}\,(\bm{u}^{*} - \bm{s}), & &
  \label{eq:step2} \\
  u_i^{n+1} &= -\ln\!\left( 1 - \big( 1 - e^{-u_i^{**}} \big)\,e^{\delta\Delta t/2} \right), & i &= 1, \ldots, N.
  \label{eq:step3}
\end{align}
By \eqref{eq:exact_R}, the reaction half steps \eqref{eq:step1} and \eqref{eq:step3} are well defined if and only if
\begin{equation}
  \label{eq:blowup_criterion}
  e^{-u_i^n} > 1 - e^{-\delta\Delta t/2}
  \qquad \text{and} \qquad
  e^{-u_i^{**}} > 1 - e^{-\delta\Delta t/2},
  \qquad i = 1, \ldots, N.
\end{equation}
If the first condition in \eqref{eq:blowup_criterion} fails, the reaction flow becomes singular during the first half step or at its endpoint. In this case, the computation stops and the \emph{numerical blow-up time} is defined as
\begin{equation}
  \label{eq:blowup_estimate}
  T^*_h = t^n + \min_{i = 1, \ldots, N} \tau_R^*(u_i^n) = t^n - \frac{1}{\delta}\,\ln\!\Big( 1 - \min_{i = 1, \ldots, N} e^{-u_i^n} \Big).
\end{equation}
Analogously, $T^*_h$ is given by \eqref{eq:blowup_estimate} with $t^n + \Delta t/2$ and $\bm{u}^{**}$ in place of $t^n$ and $\bm{u}^n$ when the second condition is violated. Condition \eqref{eq:blowup_criterion} bounds $\Delta t$ in terms of the current maximum of the numerical solution, and can be violated also when the solution of \eqref{eq:pde}--\eqref{eq:bc} exists globally. Therefore, $T^*_h$ is regarded as an approximation of $T^*$ only for sufficiently small stepsizes. The complete procedure is reported in Algorithm~\ref{alg:strang}.

\begin{algorithm}[ht]
  \caption{SPSS scheme \eqref{eq:step1}--\eqref{eq:step3} with detection of the numerical blow-up}
  \label{alg:strang}
  \begin{algorithmic}[1]
    \Require endpoints $a < b$, reaction parameter $\delta > 0$, initial datum $u_0$, number of interior nodes $N$, stepsize $\Delta t > 0$, final time $T > 0$
    \Ensure numerical solution $\bm{u}^n$ for $0 \leq t^n \leq T$, or up to the numerical blow-up time $T^*_h$
    \State $\Delta x \gets (b-a)/(N+1)$
    \For{$i = 1, \ldots, N$}
      \State $x_i \gets a + i\,\Delta x$
      \State $u_i^0 \gets u_0(x_i)$
      \State $s_i \gets \delta\,(x_i - a)(b - x_i)/2$ \Comment{stationary solution \eqref{eq:steady}}
      \State $\lambda_i \gets -4\,\Delta x^{-2} \sin^2\!\big( i\pi/(2(N+1)) \big)$ \Comment{eigenvalues \eqref{eq:eigdecomp}}
    \EndFor
    \For{$n = 0, 1, \ldots, \lfloor T/\Delta t \rfloor - 1$}
      \State $t^n \gets n\,\Delta t$
      \If{$\min_{i} e^{-u_i^n} \leq 1 - e^{-\delta\Delta t/2}$} \Comment{first condition in \eqref{eq:blowup_criterion}}
        \State $T^*_h \gets t^n - \delta^{-1} \ln\!\big( 1 - \min_{i} e^{-u_i^n} \big)$
        \State \Return $\bm{u}^0, \ldots, \bm{u}^n$ and $T^*_h$
      \EndIf
      \State $\bm{u}^{*} \gets \widetilde{\bm{\Phi}}_R^{\Delta t/2}(\bm{u}^n)$ \Comment{reaction half step \eqref{eq:step1}}
      \State $\bm{u}^{**} \gets \bm{s} + e^{\Delta t A}\,(\bm{u}^{*} - \bm{s})$ \Comment{diffusion step \eqref{eq:step2}, computed by \eqref{eq:expm_dst}}
      \If{$\min_{i} e^{-u_i^{**}} \leq 1 - e^{-\delta\Delta t/2}$} \Comment{second condition in \eqref{eq:blowup_criterion}}
        \State $T^*_h \gets t^n + \Delta t/2 - \delta^{-1} \ln\!\big( 1 - \min_{i} e^{-u_i^{**}} \big)$
        \State \Return $\bm{u}^0, \ldots, \bm{u}^n$ and $T^*_h$
      \EndIf
      \State $\bm{u}^{n+1} \gets \widetilde{\bm{\Phi}}_R^{\Delta t/2}(\bm{u}^{**})$ \Comment{reaction half step \eqref{eq:step3}}
    \EndFor
    \State \Return $\bm{u}^0, \ldots, \bm{u}^{\lfloor T/\Delta t \rfloor}$
  \end{algorithmic}
\end{algorithm}

\section{Properties of the SPSS scheme}\label{sec:properties}

In this section, we analyse the SPSS scheme \eqref{eq:step1}--\eqref{eq:step3}. We first establish fully discrete analogues of the properties (\ref{P:pos})--(\ref{P:react}). Specifically, we prove that the scheme preserves positivity and the comparison principle, while reproducing the reaction limit and the associated a priori bound at the discrete level. These properties hold without restrictions on $\Delta x$ or the mesh ratio, subject only to the conditions \eqref{eq:blowup_criterion} on $\Delta t$ that ensure the SPSS scheme is well defined. We then characterise the relation between the numerical solution initialised at zero and the fixed points of the scheme, which play the role of the steady states in (\ref{P:eq}). Finally, we establish second-order convergence in the maximum norm, uniformly with respect to the mesh ratio.

\subsection{Positivity, monotonicity, a priori bound and steady states}
\label{subsec:positivity}

Here, we address the qualitative behaviour of the numerical solution. The following result concerns the discrete counterpart of (\ref{P:pos}).
\begin{theorem}[Positivity]
  \label{thm:positivity}
  Consider the SPSS scheme \eqref{eq:step1}--\eqref{eq:step3} with $\delta > 0$. Assume that $u_i^n \geq 0$ for all $i = 1, \ldots, N$ and that the conditions \eqref{eq:blowup_criterion} hold. Then, for any $\Delta x > 0$,
  \begin{equation}
    \label{eq:positivity}
    u_i^{*} \geq 0, \qquad
    u_i^{n+1} \geq u_i^{**} \geq \frac{\delta\,\Delta x^2}{2}\big( 1 - e^{-2\Delta t/\Delta x^2} \big) > 0,
    \qquad i = 1, \ldots, N.
  \end{equation}
  Consequently, if $u_0(x) \geq 0$ for $x \in [a,b]$, the SPSS numerical solution $\bm{u}^n$ is non-negative, and positive for $n \geq 1$, as long as it is well defined.
\end{theorem}
\begin{proof}
  The statement follows from the monotonicity of the reaction flow with respect to $\tau$ and from Proposition~\ref{prop:metzler}. Since $\widetilde{\Phi}_R^{\tau}(\widetilde{w}_i^0) \geq \widetilde{w}_i^0$ for $\widetilde{w}_i^0 \geq 0$, the half step \eqref{eq:step1} gives $u_i^* \geq u_i^n \geq 0$. By the last identity in the proof of Proposition~\ref{prop:metzler}, the diffusion step \eqref{eq:step2} reads
  \begin{equation*}
    \bm{u}^{**} = e^{\Delta t A}\,\bm{u}^{*} + \delta \int_0^{\Delta t} e^{\sigma A}\,\bm{1}\, d\sigma.
  \end{equation*}
  The entries of $e^{\Delta t A}\,\bm{u}^{*}$ are non-negative by Proposition~\ref{prop:metzler}. Moreover, the entries of $e^{\sigma A}$ are non-negative and, by the identity in the proof of Proposition~\ref{prop:metzler}, its diagonal entries are at least $e^{-2\sigma/\Delta x^2}$. Hence, componentwise,
  \begin{equation*}
    \bm{u}^{**} \geq \delta \int_0^{\Delta t} e^{-2\sigma/\Delta x^2}\, d\sigma \; \bm{1} = \frac{\delta\,\Delta x^2}{2}\big( 1 - e^{-2\Delta t/\Delta x^2} \big)\,\bm{1}.
  \end{equation*}
  Finally, \eqref{eq:step3} yields $u_i^{n+1} \geq u_i^{**}$, which completes the proof.
\end{proof}
The only requirement on $\Delta t$ in Theorem~\ref{thm:positivity} is condition \eqref{eq:blowup_criterion}, which does not involve $\Delta x$. In particular, no bound on the mesh ratio $r$ is needed. The lower bound in \eqref{eq:positivity} is the discrete counterpart of the positivity of the solution of \eqref{eq:pde}--\eqref{eq:bc} at the interior points, stated in (\ref{P:pos}).

The flows \eqref{eq:exact_R} and \eqref{eq:exact_D} are both non-decreasing with respect to their initial data. The following result establishes the corresponding comparison principle (\ref{P:mono}) for the scheme.
\begin{theorem}[Monotonicity]
  \label{thm:monotonicity}
  Consider the SPSS scheme \eqref{eq:step1}--\eqref{eq:step3} with $\delta > 0$. Let $\bm{u}^n, \bm{v}^n \in \mathbb{R}^N$ satisfy $u_i^n \leq v_i^n$ for all $i = 1, \ldots, N$, and assume that the step from $\bm{v}^n$ to $\bm{v}^{n+1}$ is well defined. Then, for any $\Delta x > 0$, the step from $\bm{u}^n$ to $\bm{u}^{n+1}$ is well defined and
  \begin{equation}
    \label{eq:monotone}
    u_i^{n+1} \leq v_i^{n+1}, \qquad i = 1, \ldots, N.
  \end{equation}
  Moreover, if the numerical solution satisfies $u_i^{1} \geq u_i^{0}$ for all $i = 1, \ldots, N$, then
  \begin{equation}
    \label{eq:evolution}
    u_i^{n+1} \geq u_i^{n}, \qquad i = 1, \ldots, N,
  \end{equation}
  for each $n \geq 0$ such that $\bm{u}^{n+1}$ is well defined. In particular, \eqref{eq:evolution} holds for $\bm{u}^0 = \bm{0}$.
\end{theorem}
\begin{proof}
  We compare the two steps stage by stage. Since $e^{-u_i^n} \geq e^{-v_i^n}$, the first condition in \eqref{eq:blowup_criterion} holds for $\bm{u}^n$. The monotonicity of $\widetilde{\Phi}_R^{\tau}(\widetilde{w}_i^0)$ with respect to $\widetilde{w}_i^0$ then gives $u_i^* \leq v_i^*$. As the entries of $e^{\Delta t A}$ are non-negative, \eqref{eq:step2} implies
  \begin{equation*}
    \bm{v}^{**} - \bm{u}^{**} = e^{\Delta t A}\,(\bm{v}^{*} - \bm{u}^{*}) \geq \bm{0}.
  \end{equation*}
  The same argument applied to the second half step shows that the second condition in \eqref{eq:blowup_criterion} holds for $\bm{u}^{**}$, and yields \eqref{eq:monotone}. Assume now that $u_i^1 \geq u_i^0$ for all $i$. Then, \eqref{eq:evolution} follows by induction on $n$ from \eqref{eq:monotone}, applied to $\bm{u}^{n-1}$ and $\bm{u}^{n}$. Finally, for $\bm{u}^0 = \bm{0}$, Theorem~\ref{thm:positivity} gives $u_i^1 \geq 0 = u_i^0$.
\end{proof}
By \eqref{eq:evolution}, the numerical solution started from zero reproduces the monotone growth in time of the continuous one, stated in (\ref{P:mono}).

The following result provides the discrete counterpart of the a priori bound in (\ref{P:react}).
\begin{proposition}[A priori bound]
  \label{prop:stability}
  Consider the SPSS scheme \eqref{eq:step1}--\eqref{eq:step3} with $\delta > 0$ and initial values $u_i^0 \geq 0$, $i = 1, \ldots, N$. Set $M = \max_{i} u_i^0$. Then, for any $\Delta t > 0$ and $\Delta x > 0$, the numerical solution $\bm{u}^n$ is well defined for each $n \geq 0$ such that $2n\sinh(\delta\Delta t/2) < e^{-M}$, and satisfies
  \begin{equation}
    \label{eq:bound}
    \|\bm{u}^n\|_\infty \leq -\ln\!\left( e^{-M} - 2n\sinh\!\left( \frac{\delta\Delta t}{2} \right) \right).
  \end{equation}
\end{proposition}
\begin{proof}
  We prove by induction on $n$ that $\bm{u}^n$ is well defined, has non-negative entries and satisfies
  \begin{equation}
    \label{eq:induction}
    e^{-u_i^n} \geq \mu_n, \qquad i = 1, \ldots, N,
    \qquad \text{with} \qquad
    \mu_n = e^{-M} - 2n\sinh\!\left( \frac{\delta\Delta t}{2} \right),
  \end{equation}
  which is equivalent to \eqref{eq:bound}. The case $n = 0$ follows from the definition of $M$. Assume that the claim holds for some $n$ with $\mu_{n+1} > 0$. Then $\mu_n > 2\sinh(\delta\Delta t/2) \geq 1 - e^{-\delta\Delta t/2}$, and the first condition in \eqref{eq:blowup_criterion} holds. Hence, \eqref{eq:step1} gives
  \begin{equation*}
    e^{-u_i^*} = 1 - \big( 1 - e^{-u_i^n} \big)\,e^{\delta\Delta t/2} \geq 1 - (1 - \mu_n)\,e^{\delta\Delta t/2},
    \qquad i = 1, \ldots, N.
  \end{equation*}
  As $u_i^* \geq u_i^n \geq 0$, the bounds \eqref{eq:contraction} and \eqref{eq:source_bound} imply $u_i^{**} \leq \|\bm{u}^{*}\|_\infty + \delta\Delta t$. Therefore,
  \begin{equation*}
    e^{-u_i^{**}} \geq e^{-\delta\Delta t}\,\Big( 1 - (1 - \mu_n)\,e^{\delta\Delta t/2} \Big),
    \qquad i = 1, \ldots, N.
  \end{equation*}
  The right-hand side exceeds $1 - e^{-\delta\Delta t/2}$ if and only if $\mu_n > 2\sinh(\delta\Delta t/2)$. Hence, the second condition in \eqref{eq:blowup_criterion} holds as well, and $\bm{u}^{n+1}$ has non-negative entries by Theorem~\ref{thm:positivity}. Finally, \eqref{eq:step3} yields
  \begin{equation*}
    e^{-u_i^{n+1}} = 1 - \big( 1 - e^{-u_i^{**}} \big)\,e^{\delta\Delta t/2}
    \geq 1 - e^{\delta\Delta t/2} + e^{-\delta\Delta t/2}\,\Big( 1 - (1 - \mu_n)\,e^{\delta\Delta t/2} \Big)
    = \mu_{n+1},
  \end{equation*}
  which establishes \eqref{eq:induction} for $n+1$.
\end{proof}
Since $2n\sinh(\delta\Delta t/2) = \delta t^n + \mathcal{O}(\Delta t^2)$ for bounded $t^n$, the right-hand side of \eqref{eq:bound} is a second order approximation of $-\ln(e^{-M} - \delta t^n)$, which is the value at time $t^n$ of the solution of the reaction equation started from $M$. Consequently, for sufficiently small $\Delta t$, the scheme is well defined on any interval $[0,T]$ with $T < e^{-M}/\delta$.

At the discrete level, the counterpart of the steady states in (\ref{P:eq}) is given by the fixed points of the map $\bm{\Phi}^{\Delta t}$ in \eqref{eq:strang}. The following result relates them to the behaviour of the numerical solution started from zero.
\begin{proposition}[Fixed points]
  \label{prop:fixedpoint}
  Consider the SPSS scheme \eqref{eq:step1}--\eqref{eq:step3} with $\delta > 0$ and $\bm{u}^0 = \bm{0}$. Then, for any $\Delta x > 0$ and $\Delta t > 0$, the following statements are equivalent.
  \begin{enumerate}[label=(\roman*), ref=\roman*, leftmargin=2.5em, itemsep=2pt]
    \item \label{it:fp:bounded} The numerical solution $\bm{u}^n$ is well defined for all $n \geq 0$ and $\sup_{n \geq 0} \|\bm{u}^n\|_\infty < +\infty$.
    \item \label{it:fp:fixed} There exists $\bm{z} \in \mathbb{R}^N$ with non-negative entries such that the step \eqref{eq:step1}--\eqref{eq:step3} from $\bm{z}$ is well defined and gives $\bm{z}$.
  \end{enumerate}
  Moreover, if they hold, then $\bm{u}^n$ converges to a fixed point $\bm{z}^\infty$ of $\bm{\Phi}^{\Delta t}$ with $\bm{u}^n \leq \bm{z}^\infty \leq \bm{z}$ for all $n \geq 0$ and for every $\bm{z}$ as in (\ref{it:fp:fixed}).
\end{proposition}
\begin{proof}
  We prove the two implications separately. Assume (\ref{it:fp:fixed}). Since $\bm{u}^0 = \bm{0} \leq \bm{z}$ and the step from $\bm{z}$ is well defined, Theorem~\ref{thm:monotonicity} gives, by induction on $n$, that $\bm{u}^n$ is well defined and $\bm{u}^n \leq \bm{z}$ for all $n \geq 0$. As $\bm{u}^n \geq \bm{0}$ by Theorem~\ref{thm:positivity}, (\ref{it:fp:bounded}) holds. Moreover, $\bm{u}^n$ is non-decreasing by \eqref{eq:evolution}, and hence it converges to a vector $\bm{z}^\infty$ with $\bm{u}^n \leq \bm{z}^\infty \leq \bm{z}$. By Theorem~\ref{thm:monotonicity}, the step from $\bm{z}^\infty$ is well defined. Since $\bm{\Phi}^{\Delta t}$ is continuous where it is defined, passing to the limit in $\bm{u}^{n+1} = \bm{\Phi}^{\Delta t}(\bm{u}^n)$ gives $\bm{\Phi}^{\Delta t}(\bm{z}^\infty) = \bm{z}^\infty$.

  Assume now (\ref{it:fp:bounded}). By \eqref{eq:evolution}, $\bm{u}^n$ is non-decreasing and, being bounded by (\ref{it:fp:bounded}), it converges to a vector $\bm{z}^\infty$. We show by contradiction that the step from $\bm{z}^\infty$ is well defined. Suppose that the first condition in \eqref{eq:blowup_criterion} fails for $\bm{z}^\infty$. Since it holds for every $\bm{u}^n$, passing to the limit gives $e^{-z_i^\infty} = 1 - e^{-\delta\Delta t/2}$ for some $i$. Hence, by \eqref{eq:exact_R}, the stage $u_i^*$ of the step from $\bm{u}^n$ tends to $+\infty$ as $n \to \infty$. As shown in the proof of Theorem~\ref{thm:positivity}, the entries of $e^{\Delta t A}$ are non-negative and its diagonal entries are at least $e^{-2\Delta t/\Delta x^2}$. Then, by \eqref{eq:source_bound} and $\bm{u}^* \geq \bm{0}$,
  \begin{equation*}
    u_i^{**} \geq \big( e^{\Delta t A}\,\bm{u}^* \big)_i \geq e^{-2\Delta t/\Delta x^2}\, u_i^*.
  \end{equation*}
  By \eqref{eq:step3}, $u_i^{n+1} \geq u_i^{**}$ tends to $+\infty$ as well, which contradicts (\ref{it:fp:bounded}). The same argument, applied to the stage $\bm{u}^{**}$, excludes that the second condition in \eqref{eq:blowup_criterion} fails for $\bm{z}^\infty$. Therefore, the step from $\bm{z}^\infty$ is well defined, and $\bm{\Phi}^{\Delta t}(\bm{z}^\infty) = \bm{z}^\infty$ follows by continuity, which gives (\ref{it:fp:fixed}).

  Finally, assume that (\ref{it:fp:bounded}) and (\ref{it:fp:fixed}) hold. Since the limit $\bm{z}^\infty$ does not depend on $\bm{z}$, the first part of the proof gives $\bm{u}^n \leq \bm{z}^\infty \leq \bm{z}$ for every $\bm{z}$ as in (\ref{it:fp:fixed}), which completes the proof.
\end{proof}
Proposition~\ref{prop:fixedpoint} parallels the behaviour of the continuous solution started from zero, which is non-decreasing in time by (\ref{P:mono}). The fixed points of $\bm{\Phi}^{\Delta t}$ are, however, in general not steady states of the semi-discrete system \eqref{eq:semidiscrete}, since the latter are not left invariant by the splitting. Hence, the scheme does not reproduce (\ref{P:eq}) exactly.

\subsection{Error analysis and convergence}
\label{subsec:convergence}

Here, we prove that the SPSS scheme is second order convergent in the maximum norm, with no restriction on the mesh ratio. Since the flows \eqref{eq:exact_R} and \eqref{eq:exact_D} are exact, the error is only due to the spatial discretisation and to the splitting. Let $T < T^*$ and assume that the solution of \eqref{eq:pde}--\eqref{eq:bc} satisfies
\begin{equation}
  \label{eq:regularity}
  \frac{\partial^{j+k} u}{\partial t^j\,\partial x^k} \in C([a,b] \times [0,T]),
  \qquad 2j + k \leq 4.
\end{equation}
We denote by $\bm{U}(t) = [u(x_1,t), \ldots, u(x_N,t)]^\top \in \mathbb{R}^N$ the vector of the values of the solution at the interior nodes and by $H(\widetilde{w}_i) = \delta\,(e^{\widetilde{w}_i} - 1)$ the reaction term in \eqref{eq:subR}, which we extend componentwise to vectors. In what follows, $C$ is a positive constant independent of $n$, $\Delta t$ and $\Delta x$, not necessarily the same at each occurrence, and $\mathcal{O}(\cdot)$ stands for a vector whose maximum norm is bounded by $C$ times its argument.

The following result characterises the local error of the scheme.
\begin{lemma}
  \label{lem:local}
  Consider the map $\bm{\Phi}^{\Delta t}$ in \eqref{eq:strang} with $\delta > 0$ and homogeneous boundary data. Assume that \eqref{eq:regularity} holds and let $\bm{p}, \bm{q} \in \mathbb{R}^N$ be the vectors of entries $p_i = (b - x_i)/(b - a)$ and $q_i = (x_i - a)/(b - a)$. Then, there exists $\Delta t_0 > 0$ such that, for all $\Delta t \leq \Delta t_0$, $N \geq 1$ and $0 \leq t^n < t^{n+1} \leq T$,
  \begin{equation}
    \label{eq:local}
    \bm{U}(t^{n+1}) - \bm{\Phi}^{\Delta t}(\bm{U}(t^n))
    = -\frac{1}{2} \int_0^{\Delta t} (\Delta t - 2\sigma)\, e^{(\Delta t - \sigma) A}\,\bm{\gamma}^n\, d\sigma + \mathcal{O}(\Delta t^3 + \Delta t\,\Delta x^2),
  \end{equation}
  where $\bm{\gamma}^n = \gamma_a(t^n)\,\bm{p} + \gamma_b(t^n)\,\bm{q}$ and
  \begin{equation}
    \label{eq:gamma}
    \gamma_a(t) = \delta \left( \left( \frac{\partial u}{\partial x}(a,t) \right)^{2} - \delta \right),
    \qquad
    \gamma_b(t) = \delta \left( \left( \frac{\partial u}{\partial x}(b,t) \right)^{2} - \delta \right).
  \end{equation}
\end{lemma}
\begin{proof}
  We compare the variation of constants formula for $\bm{U}$ with an expansion of $\bm{\Phi}^{\Delta t}$, and identify their difference with the error of the trapezoidal rule. Let $t = t^n$. By \eqref{eq:pde} and \eqref{eq:regularity}, the vector $\bm{U}$ satisfies $\bm{U}'(t) = A\,\bm{U}(t) + \delta\,\bm{1} + H(\bm{U}(t)) + \mathcal{O}(\Delta x^2)$, where the last term is the truncation error of the centred difference. Hence, by \eqref{eq:exact_D},
  \begin{equation}
    \label{eq:voc}
    \bm{U}(t + \Delta t) = \bm{\Phi}_D^{\Delta t}(\bm{U}(t)) + \int_0^{\Delta t} \bm{F}(\sigma)\, d\sigma + \mathcal{O}(\Delta t\,\Delta x^2),
    \qquad
    \bm{F}(\sigma) = e^{(\Delta t - \sigma) A}\, H(\bm{U}(t + \sigma)).
  \end{equation}
  On the other hand, provided that $\Delta t$ is sufficiently small, the reaction flow satisfies
  \begin{equation*}
    \widetilde{\bm{\Phi}}_R^{\Delta t/2}(\widetilde{\bm{w}}^0) = \widetilde{\bm{w}}^0 + \frac{\Delta t}{2}\,H(\widetilde{\bm{w}}^0) + \frac{\Delta t^2}{8}\,(H'H)(\widetilde{\bm{w}}^0) + \mathcal{O}(\Delta t^3),
  \end{equation*}
  uniformly for $\widetilde{\bm{w}}^0$ in bounded sets. Applying this expansion to the two half steps and recalling that $\bm{\Phi}_D^{\Delta t}$ is affine, we obtain
  \begin{equation}
    \label{eq:expansion}
    \bm{\Phi}^{\Delta t}(\bm{U}(t)) = \bm{\Phi}_D^{\Delta t}(\bm{U}(t)) + \frac{\Delta t}{2}\,\big( \bm{F}(0) + H(\bm{W}) \big) + \frac{\Delta t^2}{8}\,\big( e^{\Delta t A}\,(H'H)(\bm{U}(t)) + (H'H)(\bm{W}) \big) + \mathcal{O}(\Delta t^3),
  \end{equation}
  where $\bm{W} = \bm{\Phi}_D^{\Delta t}\big( \widetilde{\bm{\Phi}}_R^{\Delta t/2}(\bm{U}(t)) \big)$. We denote by
  \begin{equation*}
    \bm{\Theta} = \int_0^{\Delta t} \bm{F}(\sigma)\, d\sigma - \frac{\Delta t}{2}\,\big( \bm{F}(0) + \bm{F}(\Delta t) \big)
  \end{equation*}
  the error of the trapezoidal rule applied to $\bm{F}$. Since $\bm{F}(\Delta t) = H(\bm{U}(t + \Delta t))$, subtracting \eqref{eq:expansion} from \eqref{eq:voc} yields
  \begin{equation}
    \label{eq:difference}
    \begin{split}
      \bm{U}(t + \Delta t) - \bm{\Phi}^{\Delta t}(\bm{U}(t)) = \bm{\Theta}
      &+ \frac{\Delta t}{2}\,\big( H(\bm{U}(t + \Delta t)) - H(\bm{W}) \big) \\
      &- \frac{\Delta t^2}{8}\,\big( e^{\Delta t A}\,(H'H)(\bm{U}(t)) + (H'H)(\bm{W}) \big) + \mathcal{O}(\Delta t^3 + \Delta t\,\Delta x^2).
    \end{split}
  \end{equation}
  If $\chi \in C^2([a,b])$ vanishes at $x = a$ and $x = b$, then the vector $\bm{\chi} = [\chi(x_1), \ldots, \chi(x_N)]^\top$ of its nodal values satisfies
  \begin{equation}
    \label{eq:second_difference}
    \|A\,\bm{\chi}\|_\infty \leq \max_{x \in [a,b]} |\chi''(x)|,
  \end{equation}
  since each entry of $A\,\bm{\chi}$ is the value of $\chi''$ at an intermediate point. As $u$ vanishes at the boundary, \eqref{eq:second_difference} applies to $H(u)$, to its time derivative and to $(H'H)(u)$. Consequently, $\|\bm{F}'(\sigma)\|_\infty \leq C$, and hence $\bm{\Theta} = \mathcal{O}(\Delta t^2)$. For the same reason, $e^{\Delta t A}\,(H'H)(\bm{U}(t)) = (H'H)(\bm{U}(t + \Delta t)) + \mathcal{O}(\Delta t)$. Moreover, \eqref{eq:voc} and the expansion of the first half step imply $\bm{U}(t + \Delta t) - \bm{W} = \tfrac{\Delta t}{2}\,H(\bm{U}(t + \Delta t)) + \mathcal{O}(\Delta t^2 + \Delta t\,\Delta x^2)$. By a Taylor expansion of $H$ and of $H'H$ about $\bm{U}(t + \Delta t)$, the second and the third term on the right-hand side of \eqref{eq:difference} then cancel up to $\mathcal{O}(\Delta t^3 + \Delta t\,\Delta x^2)$.

  It remains to expand $\bm{\Theta}$. By the Peano kernel representation of the trapezoidal error,
  \begin{equation*}
    \bm{\Theta} = -\frac{1}{2} \int_0^{\Delta t} \sigma\,(\Delta t - \sigma)\,\bm{F}''(\sigma)\, d\sigma,
    \qquad
    \bm{F}''(\sigma) = e^{(\Delta t - \sigma) A} \left( \frac{d^2}{d\sigma^2} - 2A\,\frac{d}{d\sigma} + A^2 \right) H(\bm{U}(t + \sigma)).
  \end{equation*}
  The first two terms in $\bm{F}''(\sigma)$ are bounded, by \eqref{eq:regularity} and \eqref{eq:second_difference}. As for the third one, $A\,H(\bm{U}(t + \sigma))$ coincides, up to $\mathcal{O}(\Delta x^2)$, with the vector of the nodal values of the second derivative of $H(u)$ with respect to $x$. By \eqref{eq:pde} and \eqref{eq:bc}, this function takes the values $\gamma_a(t + \sigma)$ and $\gamma_b(t + \sigma)$ at $x = a$ and $x = b$. Subtracting its linear interpolant at the boundary, whose nodal values are $\gamma_a(t + \sigma)\,\bm{p} + \gamma_b(t + \sigma)\,\bm{q}$, and using $\|A\|_\infty \leq 4\,\Delta x^{-2}$, we get
  \begin{equation*}
    A^2\,H(\bm{U}(t + \sigma)) = A\,\big( \gamma_a(t + \sigma)\,\bm{p} + \gamma_b(t + \sigma)\,\bm{q} \big) + \mathcal{O}(1).
  \end{equation*}
  Therefore, since $e^{(\Delta t - \sigma) A} A = -\tfrac{d}{d\sigma}\,e^{(\Delta t - \sigma) A}$, an integration by parts and the differentiability of $\gamma_a$ and $\gamma_b$ give
  \begin{equation*}
    \bm{\Theta} = -\frac{1}{2} \int_0^{\Delta t} (\Delta t - 2\sigma)\, e^{(\Delta t - \sigma) A}\,\bm{\gamma}^n\, d\sigma + \mathcal{O}(\Delta t^3),
  \end{equation*}
  which completes the proof.
\end{proof}

By Lemma~\ref{lem:local}, the local error is of size $\Delta t^2$ in the maximum norm. Its leading term originates from the values $\gamma_a$ and $\gamma_b$ in \eqref{eq:gamma} of the second derivative of $H(u)$ with respect to $x$ at the boundary, which do not vanish in general. Nevertheless, these terms do not accumulate, due to the non-negativity of the entries of $e^{\tau A}$, and the scheme is second order convergent, as established by the following result.
\begin{theorem}[Convergence]
  \label{thm:convergence}
  Consider the SPSS scheme \eqref{eq:step1}--\eqref{eq:step3} with $\delta > 0$, applied to \eqref{eq:pde}--\eqref{eq:bc} with homogeneous boundary data and $u_0 \geq 0$. Let $T < T^*$ and assume that \eqref{eq:regularity} holds. Then, there exist positive constants $C$, $\Delta t_0$ and $\Delta x_0$, independent of $\Delta t$ and $\Delta x$, such that, for all $\Delta t \leq \Delta t_0$ and $\Delta x \leq \Delta x_0$, the numerical solution $\bm{u}^n$ is well defined for $0 \leq t^n \leq T$ and satisfies
  \begin{equation}
    \label{eq:convergence}
    \max_{0 \leq t^n \leq T} \|\bm{U}(t^n) - \bm{u}^n\|_\infty \leq C\,\big( \Delta t^2 + \Delta x^2 \big).
  \end{equation}
\end{theorem}
\begin{proof}
  We combine the stability of the scheme in the maximum norm with Lemma~\ref{lem:local}, and exploit the monotonicity of $e^{\tau A}\,\bm{p}$ and $e^{\tau A}\,\bm{q}$ with respect to $\tau$ to sum the leading terms of the local errors. Let $\bm{\varepsilon}^n = \bm{U}(t^n) - \bm{u}^n$. Since $T < T^*$, the maximum
  \begin{equation*}
    K = \max_{(x,t) \in [a,b] \times [0,T]} u(x,t)
  \end{equation*}
  is finite. We argue by induction and assume that $\bm{u}^k$ is well defined with $\|\bm{\varepsilon}^k\|_\infty \leq 1$ for all $k \leq n$, which holds for $n = 0$. Then $u_i^k \leq u(x_i,t^k) + 1 \leq K + 1$, and $u_i^k \geq 0$ by Theorem~\ref{thm:positivity}.

  For $\Delta t \leq \Delta t_0$, with $\Delta t_0$ depending only on $\delta$ and $K$, we have $\delta\Delta t \leq 1$ and the flow $\widetilde{\Phi}_R^{\Delta t/2}$ is well defined on $[0, K+3]$. On this interval, $\widetilde{\Phi}_R^{\Delta t/2}(\widetilde{w}_i^0) \leq \widetilde{w}_i^0 + 1$ and the derivative of $\widetilde{\Phi}_R^{\Delta t/2}$ with respect to $\widetilde{w}_i^0$ lies in $[1, 1 + C\Delta t]$. Hence, the first stages of the steps from $\bm{u}^n$ and from $\bm{U}(t^n)$ have entries in $[0, K+2]$. By \eqref{eq:contraction} and \eqref{eq:source_bound}, the second stages have entries in $[0, K+2+\delta\Delta t] \subseteq [0, K+3]$, and both steps are well defined. Furthermore, by the mean value theorem applied to the two half steps, and since $\bm{\Phi}_D^{\Delta t}$ is affine with matrix $e^{\Delta t A}$,
  \begin{equation}
    \label{eq:stability}
    \bm{\Phi}^{\Delta t}(\bm{U}(t^n)) - \bm{\Phi}^{\Delta t}(\bm{u}^n) = e^{\Delta t A}\,\bm{\varepsilon}^n + \Delta t\,B^n\,\bm{\varepsilon}^n,
  \end{equation}
  for a matrix $B^n \in \mathbb{R}^{N \times N}$ with $\|B^n\|_\infty \leq C$. Adding \eqref{eq:local} and \eqref{eq:stability}, and solving the resulting recursion with $\bm{\varepsilon}^0 = \bm{0}$, we obtain
  \begin{equation}
    \label{eq:error_sum}
    \bm{\varepsilon}^{n+1} = \sum_{k=0}^{n} e^{(n-k)\Delta t A}\,\Big( \Delta t\,B^k\,\bm{\varepsilon}^k + \mathcal{O}(\Delta t^3 + \Delta t\,\Delta x^2) \Big)
    - \frac{1}{2} \sum_{k=0}^{n} \int_0^{\Delta t} (\Delta t - 2\sigma)\, e^{((n-k+1)\Delta t - \sigma) A}\,\bm{\gamma}^k\, d\sigma.
  \end{equation}
  We now bound the last sum in \eqref{eq:error_sum}. The vector $\bm{\eta}(\tau) = e^{\tau A}\,\bm{p}$ has non-negative entries. Moreover, it is non-increasing with respect to $\tau$, since the entries of $e^{\tau A}$ are non-negative and those of $A\,\bm{p}$ are non-positive. As the weight $\Delta t - 2\sigma$ has zero mean on $[0, \Delta t]$, the vector $\bm{\eta}(\tau - \sigma)$ can be replaced by $\bm{\eta}(\tau - \sigma) - \bm{\eta}(\tau - \Delta t/2)$ in the integral below. For $\sigma \in [0, \Delta t]$, the entries of this difference do not exceed those of $\bm{\eta}(\tau - \Delta t) - \bm{\eta}(\tau)$ in absolute value. Hence, componentwise,
  \begin{equation*}
    \left| \int_0^{\Delta t} (\Delta t - 2\sigma)\,\bm{\eta}(\tau - \sigma)\, d\sigma \right|
    \leq \frac{\Delta t^2}{2}\,\big( \bm{\eta}(\tau - \Delta t) - \bm{\eta}(\tau) \big),
    \qquad \tau \geq \Delta t.
  \end{equation*}
  For $\tau = (n-k+1)\Delta t$, the right-hand side has non-negative entries. Hence, the factors $\gamma_a(t^k)$ in $\bm{\gamma}^k$ can be bounded by $\max_{t \in [0,T]} |\gamma_a(t)|$, and the sum over $k$ of the right-hand side telescopes and does not exceed $\tfrac{\Delta t^2}{2}\,\bm{p}$. The same argument applies to $\bm{q}$. Since $\bm{p} + \bm{q} = \bm{1}$, the last sum in \eqref{eq:error_sum} is bounded in the maximum norm by $\tfrac{\Delta t^2}{4} \max_{t \in [0,T]} \max\{|\gamma_a(t)|, |\gamma_b(t)|\}$. Therefore, by \eqref{eq:contraction},
  \begin{equation*}
    \|\bm{\varepsilon}^{n+1}\|_\infty \leq C\,\Delta t \sum_{k=0}^{n} \|\bm{\varepsilon}^k\|_\infty + C\,\big( \Delta t^2 + \Delta x^2 \big).
  \end{equation*}
  The discrete Gronwall lemma then yields $\|\bm{\varepsilon}^{n+1}\|_\infty \leq C\,(\Delta t^2 + \Delta x^2)$. For $\Delta t_0$ and $\Delta x_0$ sufficiently small, the right-hand side does not exceed $1$, which closes the induction and completes the proof.
\end{proof}
The estimate \eqref{eq:convergence} relies on the compatibility of the reaction term in \eqref{eq:decomposition} with the boundary conditions, which makes $A\,H(\bm{U}(t))$ bounded uniformly with respect to $\Delta x$. Assumption \eqref{eq:regularity} entails compatibility conditions between $u_0$ and the boundary data at $t = 0$, which are not satisfied, for instance, by $u_0 = 0$.

\section{A compact nonstandard finite difference scheme}\label{NSFD}

In this section, we construct a compact NSFD scheme for \eqref{eq:pde}--\eqref{eq:bc}, following the modelling rules of Mickens \cite{Mickens2020} and the notion of dynamic consistency of Anguelov and Lubuma \cite{AnguelovLubuma2001}. The proposed method combines the exact scheme of the reaction equation with a fourth order compact discretisation of the diffusion term. Its construction, qualitative behaviour and convergence are addressed in Sections~\ref{ns:sec:construction}, \ref{ns:sec:properties} and~\ref{ns:sec:convergence}, respectively.

\subsection{Construction of the scheme}\label{ns:sec:construction}

Throughout this section, we write $f(u) = \delta\,e^{u}$ and use the mesh $x_i$, $i = 0, \ldots, N+1$, of Section~\ref{sec:splitting}. As for the SPSS scheme, we denote by $\bm{u}^n = [u_1^n, \ldots, u_N^n]^\top \in \mathbb{R}^N$ the numerical solution at time $t^n$, with $u_i^n \approx u(x_i,t^n)$. The NSFD scheme is formulated for general Dirichlet data in \eqref{eq:bc}, and it also involves the values at the boundary nodes, which we denote by $u_0^n = g_a(t^n)$ and $u_{N+1}^n = g_b(t^n)$. Given values $\chi_0, \ldots, \chi_{N+1}$ at the nodes, we denote by
\begin{equation}\label{ns:P}
  \delta_x^2 \chi_i = \frac{\chi_{i-1}-2\chi_i+\chi_{i+1}}{\Delta x^2},
  \qquad
  P\chi_i = \frac{1}{12}\big(\chi_{i-1}+10\,\chi_i+\chi_{i+1}\big),
  \qquad i=1,\dots,N,
\end{equation}
the centred second difference and the three-point averaging operator, respectively. Both operators are applied in the same way to other quantities defined at the nodes, such as $f(u_j^n)$, for which we write $Pf(u_i^n)$, and to the nodal values $\chi_j = \chi(x_j)$ of a function $\chi$. Every sufficiently smooth function $\chi$ satisfies
\begin{equation}\label{ns:numerov}
  \delta_x^2 \chi(x_i) = P\chi''(x_i) - \frac{\Delta x^4}{240}\,\chi^{(6)}(x_i) + \mathcal{O}(\Delta x^6),
\end{equation}
which is the basis of the classical fourth order compact (Numerov) discretisation of the second derivative.

The time discretisation is built on the scalar reaction equation $w'(t) = \delta\,e^{w(t)}$. Since its solution satisfies $\frac{d}{dt}e^{-w(t)} = -\delta$, the relation
\begin{equation}\label{ns:exact}
  e^{-w^{n+1}} = e^{-w^{n}} - \delta\,\Delta t
\end{equation}
holds exactly for $w^n = w(t^n)$. Hence, \eqref{ns:exact} is the exact finite difference scheme of the reaction equation, and its solution operator is $w^{n+1} = \Phi_R^{\Delta t}(w^n)$, with $\Phi_R^{\Delta t}$ as in \eqref{ns:odesol}. The scheme \eqref{ns:exact} can be written in the two equivalent nonstandard forms
\begin{align}
  \frac{w^{n+1}-w^{n}}{\Delta t} &= \delta\,\mathcal{E}\big(w^{n},w^{n+1}\big),
  & \mathcal{E}\big(w^{n},w^{n+1}\big) &= \frac{w^{n+1}-w^{n}}{e^{-w^{n}}-e^{-w^{n+1}}}, \label{ns:nonlocal}\\[2pt]
  \frac{w^{n+1}-w^{n}}{\varphi(\Delta t,w^{n})} &= \delta\,e^{w^{n}},
  & \varphi(\Delta t,w) &= \frac{-\ln\!\big(1-\delta\,\Delta t\,e^{w}\big)}{\delta\,e^{w}}. \label{ns:phi}
\end{align}
In \eqref{ns:nonlocal}, the exponential non-linearity is approximated non-locally on the time grid by the reciprocal of the mean value of $e^{-w}$ over $[w^n,w^{n+1}]$, which tends to $e^{w^{n}}$ as $w^{n+1} \to w^{n}$. In \eqref{ns:phi}, the same scheme is the forward Euler method with the denominator function $\varphi(\Delta t,w)$, which is defined as long as $\delta\,\Delta t\,e^{w}<1$, i.e., as long as $\Delta t$ is smaller than the residual life span $e^{-w}/\delta$ of the reaction solution. Moreover, $\varphi(\Delta t,w)=\Delta t\,\psi(\delta\,\Delta t\,e^{w})$, where
\begin{equation}\label{ns:psi}
  \psi(\zeta) = \frac{-\ln(1-\zeta)}{\zeta} = \sum_{k=0}^{\infty}\frac{\zeta^{k}}{k+1}, \qquad 0 < \zeta < 1,
\end{equation}
is strictly increasing, tends to $1$ as $\zeta \to 0^+$ and diverges as $\zeta \to 1^-$. In particular, $\varphi(\Delta t,w) = \Delta t + \frac{1}{2}\,\delta\,e^{w}\,\Delta t^2 + \mathcal{O}(\Delta t^3)$.

Given $\bm{u}^n$ and the boundary values $u_0^n$ and $u_{N+1}^n$, we define the \emph{local reaction numbers}, the denominator functions and the \emph{local mesh ratios}
\begin{equation}\label{ns:local}
  \zeta_j^n = \delta\,\Delta t\,e^{u_j^n}, \qquad
  \varphi_j^n = \Delta t\,\psi(\zeta_j^n), \qquad
  r_j^n = \frac{\varphi_j^n}{\Delta x^2} = r\,\psi(\zeta_j^n), \qquad j=0,\dots,N+1,
\end{equation}
respectively. In order to couple the exact scheme of the reaction equation with the diffusion, we measure the deviation of $u_j^{n+1}$ from the value $\Phi_R^{\Delta t}(u_j^n)$ produced by the reaction alone. Specifically, we define the \emph{diffusion residual}
\begin{equation}\label{ns:rho}
  \rho_j^n = \frac{u_j^{n+1}-u_j^{n}}{\varphi_j^n}-\delta\,e^{u_j^n}
           = \frac{u_j^{n+1}-\Phi_R^{\Delta t}(u_j^n)}{\varphi_j^n}, \qquad j=0,\dots,N+1,
\end{equation}
where the second equality follows from \eqref{ns:phi}. The following result characterises the diffusion residual of the solution of \eqref{eq:pde}.
\begin{lemma}\label{ns:lem:rho}
  Let $u$ be a sufficiently smooth solution of \eqref{eq:pde} and denote by $\rho_j^n$ the residual \eqref{ns:rho} with $u(x_j,t^n)$ and $u(x_j,t^{n+1})$ in place of $u_j^n$ and $u_j^{n+1}$. Set $t^{n+1/2} = t^n + \Delta t/2$. Then
  \begin{equation}\label{ns:rhoexp}
    \begin{split}
      \rho_j^n = \frac{\partial^2 u}{\partial x^2}\big(x_j,t^{n+1/2}\big)
      &+ \Delta t^2 \bigg(\frac{1}{6}\,\frac{\partial^3 u}{\partial t^3}-\frac{f(u)}{4}\,\frac{\partial^2 u}{\partial t^2}-\frac{f(u)^2}{12}\,\frac{\partial u}{\partial t}-\frac{1}{8}\,\frac{\partial^4 u}{\partial t^2\,\partial x^2}\bigg)+ \mathcal{O}(\Delta t^3),
    \end{split}
  \end{equation}
  where the terms in brackets are evaluated at $(x_j,t^n)$. Moreover, $\rho_j^n=0$ for spatially homogeneous solutions.
\end{lemma}
\begin{proof}
  We expand the two terms of the residual with respect to $\Delta t$. By \eqref{ns:psi}, $1/\psi(\zeta) = 1-\zeta/2-\zeta^2/12+\mathcal{O}(\zeta^3)$. Then, with $u$ and its derivatives evaluated at $(x_j,t^n)$, the expansions
  \begin{equation*}
    \begin{split}
      &\frac{1}{\varphi_j^n} = \frac{1}{\Delta t}\Big(1-\frac{\Delta t\,f(u)}{2}-\frac{\Delta t^2f(u)^2}{12}+\mathcal{O}(\Delta t^3)\Big),\\
      &u(x_j,t^{n+1})-u(x_j,t^{n})= \Delta t\,\frac{\partial u}{\partial t}+\frac{\Delta t^2}{2}\,\frac{\partial^2 u}{\partial t^2}+\frac{\Delta t^3}{6}\,\frac{\partial^3 u}{\partial t^3}+\mathcal{O}(\Delta t^4)
    \end{split}
  \end{equation*}
  give
  \begin{equation*}
    \begin{split}
      \rho_j^n = \bigg(\frac{\partial u}{\partial t}-f(u)\bigg)
      &+\frac{\Delta t}{2}\,\bigg(\frac{\partial^2 u}{\partial t^2}-f(u)\,\frac{\partial u}{\partial t}\bigg)+\Delta t^2\bigg(\frac{1}{6}\,\frac{\partial^3 u}{\partial t^3}-\frac{f(u)}{4}\,\frac{\partial^2 u}{\partial t^2}-\frac{f(u)^2}{12}\,\frac{\partial u}{\partial t}\bigg)+\mathcal{O}(\Delta t^3).
    \end{split}
  \end{equation*}
  By \eqref{eq:pde} and its derivative with respect to $t$,
  \begin{equation*}
    \frac{\partial u}{\partial t}-f(u) = \frac{\partial^2 u}{\partial x^2},
    \qquad
    \frac{\partial^2 u}{\partial t^2}-f(u)\,\frac{\partial u}{\partial t} = \frac{\partial^3 u}{\partial t\,\partial x^2}.
  \end{equation*}
  Therefore, \eqref{ns:rhoexp} follows from
  \begin{equation*}
    \frac{\partial^2 u}{\partial x^2}\big(x_j,t^{n+1/2}\big) = \frac{\partial^2 u}{\partial x^2}+\frac{\Delta t}{2}\,\frac{\partial^3 u}{\partial t\,\partial x^2}+\frac{\Delta t^2}{8}\,\frac{\partial^4 u}{\partial t^2\,\partial x^2}+\mathcal{O}(\Delta t^3).
  \end{equation*} Finally, $\rho_j^n = 0$ for spatially homogeneous solutions, since \eqref{ns:phi} is exact for the reaction equation.
\end{proof}

Applying the averaging operator $P$ to \eqref{ns:rhoexp}, using \eqref{ns:numerov} at time $t^{n+1/2}$ and replacing $u(\cdot,t^{n+1/2})$ by the average of its values at $t^n$ and $t^{n+1}$, we obtain the NSFD scheme
\begin{equation}\label{ns:scheme}
  P\rho_i^n = \frac12\,\delta_x^2\big(u_i^{n+1}+u_i^{n}\big), \qquad i=1,\dots,N.
\end{equation}
Written out in full, \eqref{ns:scheme} reads
\begin{equation}\label{ns:schemefull}
\begin{aligned}
  \frac{1}{12}\bigg(\frac{u_{i-1}^{n+1}-u_{i-1}^{n}}{\varphi_{i-1}^n}
  &+10\,\frac{u_{i}^{n+1}-u_{i}^{n}}{\varphi_{i}^n}
  +\frac{u_{i+1}^{n+1}-u_{i+1}^{n}}{\varphi_{i+1}^n}\bigg)
  = \frac{u_{i-1}^{n+1}-2u_i^{n+1}+u_{i+1}^{n+1}}{2\,\Delta x^2}\\
  &+\frac{u_{i-1}^{n}-2u_i^{n}+u_{i+1}^{n}}{2\,\Delta x^2}
  +\frac{\delta}{12}\Big(e^{u_{i-1}^n}+10\,e^{u_i^n}+e^{u_{i+1}^n}\Big),
  \qquad i=1,\dots,N.
\end{aligned}
\end{equation}
The scheme \eqref{ns:schemefull} is nonstandard in the sense of \cite{Mickens2020,AnguelovLubuma2001}. Specifically, the time derivative is approximated by two-level differences with the solution-dependent denominator functions $\varphi_j^n$, distributed non-locally over three nodes, and the reaction term is approximated non-locally in space by the weights of $P$ and, through \eqref{ns:nonlocal}, in time. Moreover, the unknowns $u_j^{n+1}$ enter \eqref{ns:schemefull} linearly, so that no non-linear algebraic system has to be solved at each step.

\begin{remark}\label{ns:rem:heat}
  As $\delta\to0$, we have $\varphi_j^n\to\Delta t$, and the scheme \eqref{ns:schemefull} reduces to
  \begin{equation*}
    (1-6r)\,u_{i-1}^{n+1}+(10+12r)\,u_i^{n+1}+(1-6r)\,u_{i+1}^{n+1}
    =(1+6r)\,u_{i-1}^{n}+(10-12r)\,u_i^{n}+(1+6r)\,u_{i+1}^{n},
  \end{equation*}
  which is the high order scheme of Crandall and Douglas for the heat equation \cite{Crandall1955,Douglas1956}. It is of order $\mathcal{O}(\Delta t^2+\Delta x^4)$, it preserves positivity for $1/6\le r\le5/6$, and it is explicit for $r=1/6$. Hence, the NSFD scheme can be regarded as its nonstandard extension to the reactive case $\delta>0$.
\end{remark}

For the implementation and the analysis, we write \eqref{ns:scheme} in operator form. We set
\begin{equation}\label{ns:kappa}
  \kappa_j^n = \frac{\Delta x^2}{12\,\varphi_j^n} = \frac{1}{12\,r_j^n}, \qquad j=0,\dots,N+1,
\end{equation}
and, given values $\chi_0, \ldots, \chi_{N+1}$ at the nodes, we define the three-point operators
\begin{align}
  \mathcal{L}^n \chi_i &= -\big(\tfrac12-\kappa_{i-1}^n\big)\,\chi_{i-1}+\big(1+10\,\kappa_i^n\big)\,\chi_i
               -\big(\tfrac12-\kappa_{i+1}^n\big)\,\chi_{i+1}, & i&=1,\dots,N, \label{ns:L}\\
  \mathcal{B}^n \chi_i &= \phantom{-}\big(\tfrac12+\kappa_{i-1}^n\big)\,\chi_{i-1}+\big(10\,\kappa_i^n-1\big)\,\chi_i
               +\big(\tfrac12+\kappa_{i+1}^n\big)\,\chi_{i+1}, & i&=1,\dots,N. \label{ns:B}
\end{align}
Then $\mathcal{L}^n \chi_i - \mathcal{B}^n \chi_i = -\Delta x^2\,\delta_x^2 \chi_i$. Multiplying \eqref{ns:scheme} by $\Delta x^2$ and recalling \eqref{ns:kappa}, we get the equivalent form
\begin{equation}\label{ns:LB}
  \mathcal{L}^n u_i^{n+1} = \mathcal{B}^n u_i^{n}+\Delta x^2\,Pf(u_i^n), \qquad i=1,\dots,N.
\end{equation}
Since the boundary values $u_0^{n+1}$ and $u_{N+1}^{n+1}$ are given, \eqref{ns:LB} is a tridiagonal linear system $L^n\bm{u}^{n+1}=\bm{d}^n$. Here, $L^n\in\mathbb{R}^{N\times N}$ is the matrix of $\mathcal{L}^n$ restricted to the interior nodes, and $\bm{d}^n \in \mathbb{R}^N$ collects the right-hand side of \eqref{ns:LB} and the terms of $\mathcal{L}^n u_1^{n+1}$ and $\mathcal{L}^n u_N^{n+1}$ that contain the boundary values.

The properties of the scheme rely on the condition
\begin{equation}\label{ns:C}
  \frac16\;\le\; r_j^n\;\le\;\frac56, \qquad j=0,\dots,N+1,
\end{equation}
which is equivalent to $1/10\le\kappa_j^n\le1/2$. It is the nonstandard counterpart of the positivity window in Remark~\ref{ns:rem:heat}, with the mesh ratio $r$ replaced by the local mesh ratios $r_j^n$. Under \eqref{ns:C}, the off-diagonal entries of $L^n$ are non-positive and
\begin{equation}\label{ns:omega}
  \bigl(1+10\kappa^n_i\bigr)-\bigl(\tfrac12-\kappa^n_{i-1}\bigr)-\bigl(\tfrac12-\kappa^n_{i+1}\bigr) = \omega_i^n,
  \qquad
  \omega_i^n = \kappa^n_{i-1}+10\,\kappa^n_i+\kappa^n_{i+1}\ge\frac65,
  \qquad i=1,\dots,N,
\end{equation}
where the first and the last row of $L^n$ lack one off-diagonal entry. Hence, $L^n$ is strictly diagonally dominant, the system $L^n\bm{u}^{n+1}=\bm{d}^n$ has a unique solution and $(L^n)^{-1}$ has non-negative entries (see, for instance, \cite{berman1979}). The following result expresses \eqref{ns:C} as a bound on the numerical solution.
\begin{lemma}\label{ns:lem:window}
  Let $1/6 \le r < 5/6$ and denote by $\zeta_r\in(0,1)$ the solution of $\psi(\zeta_r)= 5/(6r)$. Then \eqref{ns:C} holds if and only if
  \begin{equation}\label{ns:ceiling}
    \max_{0\le j\le N+1} \zeta_j^n \le \zeta_r, \qquad\text{or, equivalently,}\qquad
    \max_{0\le j\le N+1} u_j^n\;\le\;\ln\!\Big(\frac{\zeta_r}{\delta\,\Delta t}\Big).
  \end{equation}
\end{lemma}
\begin{proof}
  Since $\psi\ge1$, we have $r_j^n=r\,\psi(\zeta_j^n)\ge r\ge1/6$. The upper bound in \eqref{ns:C} reads $\psi(\zeta_j^n)\le5/(6r)$, which is equivalent to $\zeta_j^n \le \zeta_r$ because $\psi$ is strictly increasing.
\end{proof}
The mesh ratios in Lemma~\ref{ns:lem:window} correspond to $\Delta x^2/6 \leq \Delta t < 5\,\Delta x^2/6$. Hence, within the window, the time step cannot be refined independently of the spatial one.

By Lemma~\ref{ns:lem:window}, condition \eqref{ns:C} holds as long as $\max_j\zeta_j^n \le \zeta_r$. At the first time level at which this inequality is violated, the computation stops and the numerical blow-up time is defined as
\begin{equation}\label{ns:Tstar}
  T_h^* = t^n+\min_{0\le j\le N+1}\frac{e^{-u_j^n}}{\delta}=t^n+\frac{e^{-M^n}}{\delta},
  \qquad M^n = \max_{0 \leq j \leq N+1} u_j^n.
\end{equation}
This estimate relies on the blow-up of \eqref{eq:pde} being of reaction type, in the sense that $u(x^*,t)$ behaves like $-\ln(\delta(T^*-t))$ as $t\to T^*$ at the blow-up point $x^*$ \cite{FriedmanMcLeod1985} (see also \cite{Nakagawa1976} for the approximation of blow-up times by finite differences). By \eqref{ns:local}, $T_h^* - t^n = \Delta t/\max_j \zeta_j^n < \Delta t/\zeta_r$. The bound $\Delta t/\zeta_r$ is close to $\Delta t$ for $r = 1/6$, but it is about $12.7\,\Delta t$ for $r = 0.8$ and diverges as $r \to 5/6$. Moreover, as for the SPSS scheme, the criterion can be met also when the solution of \eqref{eq:pde}--\eqref{eq:bc} exists globally. For instance, for $\delta < \dFK$, $u_0 = 0$ and homogeneous boundary data, it is met at $n = 0$ whenever $\delta\,\Delta t > \zeta_r$. The complete procedure is reported in Algorithm~\ref{ns:alg}.

\begin{algorithm}[ht]
  \caption{NSFD scheme \eqref{ns:LB} with detection of the numerical blow-up}
  \label{ns:alg}
  \begin{algorithmic}[1]
    \Require endpoints $a < b$, reaction parameter $\delta > 0$, non-negative initial datum $u_0$ and boundary data $g_a$, $g_b$, number of interior nodes $N$, mesh ratio $r \in [1/6, 5/6)$, final time $T > 0$
    \Ensure numerical solution $\bm{u}^n$ for $0 \leq t^n \leq T$, or up to the numerical blow-up time $T^*_h$
    \State $\Delta x \gets (b-a)/(N+1)$, \ $\Delta t \gets r\,\Delta x^2$
    \State $\zeta_r \gets$ solution of $\psi(\zeta_r) = 5/(6r)$ \Comment{Lemma~\ref{ns:lem:window}}
    \For{$i = 1, \ldots, N$}
      \State $x_i \gets a + i\,\Delta x$
      \State $u_i^0 \gets u_0(x_i)$
    \EndFor
    \State $u_0^0 \gets g_a(0)$, \ $u_{N+1}^0 \gets g_b(0)$ \Comment{boundary values}
    \For{$n = 0, 1, \ldots, \lfloor T/\Delta t \rfloor - 1$}
      \State $t^n \gets n\,\Delta t$
      \State $\zeta_j^n \gets \delta\,\Delta t\,e^{u_j^n}$, \ $j = 0, \ldots, N+1$ \Comment{local reaction numbers \eqref{ns:local}}
      \If{$\max_j \zeta_j^n > \zeta_r$} \Comment{condition \eqref{ns:ceiling} violated}
        \State $T^*_h \gets t^n + \min_j e^{-u_j^n}/\delta$ \Comment{blow-up time \eqref{ns:Tstar}}
        \State \Return $\bm{u}^0, \ldots, \bm{u}^n$ and $T^*_h$
      \EndIf
      \State $\kappa_j^n \gets 1/\big(12\,r\,\psi(\zeta_j^n)\big)$, \ $j = 0, \ldots, N+1$ \Comment{weights \eqref{ns:kappa}}
      \State $u_0^{n+1} \gets g_a(t^{n+1})$, \ $u_{N+1}^{n+1} \gets g_b(t^{n+1})$
      \State $d_i^n \gets \mathcal{B}^n u_i^n + \Delta x^2\,P f(u_i^n)$, \ $i = 1, \ldots, N$ \Comment{\eqref{ns:B} and \eqref{ns:P}}
      \State $d_1^n \gets d_1^n + (\tfrac12 - \kappa_0^n)\,u_0^{n+1}$, \ $d_N^n \gets d_N^n + (\tfrac12 - \kappa_{N+1}^n)\,u_{N+1}^{n+1}$ \Comment{boundary terms of \eqref{ns:L}}
      \State solve $L^n\bm{u}^{n+1} = \bm{d}^n$ \Comment{\eqref{ns:LB}, Thomas algorithm}
    \EndFor
    \State \Return $\bm{u}^0, \ldots, \bm{u}^{\lfloor T/\Delta t \rfloor}$
  \end{algorithmic}
\end{algorithm}

\subsection{Positivity, a priori bound, reaction limit and equilibria}\label{ns:sec:properties}

We compare the qualitative behaviour of the NSFD numerical solution with the properties (\ref{P:pos})--(\ref{P:eq}). The following result concerns positivity within the window \eqref{ns:C}, together with a bound on a single step.
\begin{theorem}[Positivity and one-step bound]\label{ns:thm:pos}
  Consider the NSFD scheme \eqref{ns:LB} with $\delta > 0$. Assume that $u_j^n\ge0$ for $j=0,\dots,N+1$, that $g_a(t^{n+1}),g_b(t^{n+1})\ge0$ and that \eqref{ns:C} holds. Then, for any $\Delta x > 0$,
  \begin{equation}\label{ns:pos}
    u_i^{n+1}\ge\frac{\delta\,\Delta x^2}{6}>0, \qquad i=1,\dots,N.
  \end{equation}
  Moreover, let $M \geq 0$ be such that $u_j^n \leq M$ for $j = 0, \ldots, N+1$ and $\delta\,\Delta t\,e^{M} < 1$. If $g_a(t^{n+1}), g_b(t^{n+1}) \leq \Phi_R^{\Delta t}(M)$, then $u_i^{n+1} \leq \Phi_R^{\Delta t}(M)$ for $i = 1, \ldots, N$.
\end{theorem}
\begin{proof}
  Both bounds follow from the sign pattern of the operators in \eqref{ns:LB} and from the non-negativity of $(L^n)^{-1}$. By \eqref{ns:C}, all the coefficients of $\mathcal{B}^n$ in \eqref{ns:B} are non-negative, since $10\kappa_i^n-1\ge0$. As $e^{u_j^n}\ge1$, we have $Pf(u_i^n)\ge\delta$. Hence, the entries of $\bm{d}^n$, which include the non-negative boundary terms $(\tfrac12-\kappa_0^n)\,u_0^{n+1}$ and $(\tfrac12-\kappa_{N+1}^n)\,u_{N+1}^{n+1}$, are not smaller than $\delta\,\Delta x^2$. Denote by $D^n$ the diagonal part of $L^n$. The matrix $D^n - L^n$ has non-negative entries and, by the strict diagonal dominance of $L^n$, the Neumann series of $(L^n)^{-1}$ in powers of $(D^n)^{-1}(D^n-L^n)$ converges. Therefore, $(L^n)^{-1}\ge(D^n)^{-1}$ entrywise, and \eqref{ns:pos} follows from $1+10\kappa_i^n\le6$.

  For the upper bound, set $\widehat{M} = \Phi_R^{\Delta t}(M)$. The quantity $\omega_i^n$ in \eqref{ns:omega} is the sum of the coefficients in the row $i$ of both \eqref{ns:L} and \eqref{ns:B}. Since $\psi$ is increasing, $\varphi_j^n \leq \varphi(\Delta t, M)$. Therefore, $\omega_i^n \geq \Delta x^2/\varphi(\Delta t, M)$. Moreover, $\delta e^{M}\varphi(\Delta t, M) = \widehat{M} - M$ by \eqref{ns:phi}. As the coefficients of $\mathcal{B}^n$ are non-negative, we get
  \begin{equation*}
    \mathcal{B}^n u_i^n + \Delta x^2\,Pf(u_i^n) \leq \omega_i^n M + \Delta x^2\,\delta e^{M} \leq \omega_i^n \widehat{M},
    \qquad i = 1, \ldots, N.
  \end{equation*}
  The boundary terms are bounded by $(\tfrac12 - \kappa_0^n)\widehat{M}$ and $(\tfrac12 - \kappa_{N+1}^n)\widehat{M}$, while the first and the last entries of $L^n\bm{1}$ exceed $\omega_1^n$ and $\omega_N^n$ by $\tfrac12 - \kappa_0^n$ and $\tfrac12 - \kappa_{N+1}^n$, respectively. Hence, $\bm{d}^n \leq \widehat{M}\,L^n\bm{1}$ componentwise. Since $(L^n)^{-1}$ has non-negative entries, this yields $\bm{u}^{n+1} \leq \widehat{M}\,\bm{1}$, which completes the proof.
\end{proof}

Unlike the SPSS scheme (Theorem~\ref{thm:monotonicity}), the NSFD scheme does not reproduce in general the comparison principle in (\ref{P:mono}), since the weights $\kappa_j^n$ depend on $u_j^n$. 
The following result provides the discrete counterpart of the a priori bound in (\ref{P:react}).
\begin{corollary}[A priori bound]\label{ns:cor:bound}
  Consider the NSFD scheme \eqref{ns:LB} with $\delta > 0$ and initial values $u_j^0\ge0$, $j = 0, \ldots, N+1$. Assume that $0\le g_a(t),g_b(t)\le \Phi_R^{t}(M^0)$ for $0 \leq t < e^{-M^0}/\delta$, with $M^0$ as in \eqref{ns:Tstar}. If \eqref{ns:C} holds at the time levels $0,\dots,n-1$ and $t^n<e^{-M^0}/\delta$, then
  \begin{equation}\label{ns:apriori}
    0\;\le\;u_j^n\;\le\;-\ln\!\big(e^{-M^0}-\delta\,t^n\big), \qquad j=0,\dots,N+1 .
  \end{equation}
\end{corollary}
\begin{proof}
  We proceed by induction on $n$. The case $n = 0$ follows from the definition of $M^0$. Assume that \eqref{ns:apriori} holds at the level $n$, that \eqref{ns:C} holds at the levels $0,\dots,n$ and that $t^{n+1}<e^{-M^0}/\delta$. Then Theorem~\ref{ns:thm:pos} applies with $M=\Phi_R^{t^n}(M^0)$, for which $\delta\,\Delta t\,e^{M} = \delta\,\Delta t/(e^{-M^0}-\delta\,t^n) < 1$. Since $\Phi_R^{\Delta t}(\Phi_R^{t^n}(M^0))=\Phi_R^{t^{n+1}}(M^0)$, the boundary data satisfy its assumptions, and we obtain \eqref{ns:apriori} at the level $n+1$.
\end{proof}
Differently from the SPSS case \eqref{eq:bound}, the bound \eqref{ns:apriori} coincides with the one in (\ref{P:react}), but it requires \eqref{ns:C} at all the previous time levels. The following result addresses the reaction limit in (\ref{P:react}).
\begin{theorem}[Reaction limit]\label{ns:thm:reaction}
  Consider the NSFD scheme \eqref{ns:LB} with $\delta > 0$. Let $u_j^n=w^n$ for $j=0,\dots,N+1$, with $\delta\,\Delta t\,e^{w^n}<1$, and assume that $g_a(t^{n+1})=g_b(t^{n+1})=\Phi_R^{\Delta t}(w^n)$. Then, for any $\Delta x>0$, the step \eqref{ns:LB} is well defined and $u_i^{n+1}=\Phi_R^{\Delta t}(w^n)$ for $i=1,\dots,N$.
\end{theorem}
\begin{proof}
  For $u_j^{n+1}=\Phi_R^{\Delta t}(w^n)$, $j=0,\dots,N+1$, the residuals \eqref{ns:rho} vanish, and so do the second differences at both time levels. Hence, \eqref{ns:scheme} is satisfied. Since $\kappa_j^n$ takes the same value $\kappa>0$ for all $j$, the matrix $L^n$ is strictly diagonally dominant, as $1+10\kappa > |1-2\kappa|$. Therefore, the solution of \eqref{ns:LB} is unique, which completes the proof.
\end{proof}
By Theorem~\ref{ns:thm:reaction}, for a constant initial datum and boundary data that follow the reaction dynamics, the NSFD scheme reproduces exactly the spatially homogeneous solution in (\ref{P:react}), for every $\Delta x$ and $\Delta t$, as long as it is defined. In this case, \eqref{ns:Tstar} gives the exact blow-up time $e^{-u_0}/\delta$, at whatever time level the computation stops.

Finally, the following result identifies the equilibria of the NSFD scheme, which play the role of the steady states in (\ref{P:eq}).
\begin{theorem}[Equilibria]\label{ns:thm:equilibria}
  Consider the NSFD scheme \eqref{ns:scheme} with $\delta>0$ and time-independent boundary data $g_a$ and $g_b$. Let $\bm{z}=[z_1,\dots,z_N]^\top\in\mathbb{R}^N$, set $z_0=g_a$ and $z_{N+1}=g_b$, and assume that $\delta\,\Delta t\,e^{z_j}<1$ for $j=0,\dots,N+1$. Then \eqref{ns:scheme} holds with $\bm{u}^{n+1}=\bm{u}^{n}=\bm{z}$ if and only if
  \begin{equation}\label{ns:bratuh}
    \delta_x^2 z_i+Pf(z_i)=0, \qquad i=1,\dots,N.
  \end{equation}
\end{theorem}
\begin{proof}
  For $\bm{u}^{n+1}=\bm{u}^{n}=\bm{z}$, the residuals \eqref{ns:rho} are $\rho_j^n=-\delta\,e^{z_j}$, $j=0,\dots,N+1$, whatever the value of $\varphi_j^n$. Hence, \eqref{ns:scheme} reads $-Pf(z_i)=\delta_x^2 z_i$, which corresponds to \eqref{ns:bratuh}.
\end{proof}
By Theorem~\ref{ns:thm:equilibria}, the equilibria of the NSFD scheme do not depend on $\Delta t$, and \eqref{ns:bratuh} is the fourth order compact discretisation of the Bratu--Gelfand problem in (\ref{P:eq}). Indeed, by \eqref{ns:numerov}, every smooth function $\chi$ satisfies
\begin{equation*}
  \delta_x^2\chi(x_i)+Pf(\chi(x_i)) = P\big(\chi''+\delta\,e^{\chi}\big)(x_i)-\frac{\Delta x^4}{240}\,\chi^{(6)}(x_i)+\mathcal{O}(\Delta x^6).
\end{equation*}

\subsection{Error analysis and convergence}\label{ns:sec:convergence}

In this section, we prove that the NSFD scheme converges with order four in space when the mesh ratio is fixed in the window of Lemma~\ref{ns:lem:window}. Denote by $\theta_i^n$ the residual of \eqref{ns:scheme} evaluated on a smooth solution $u$ of \eqref{eq:pde}--\eqref{eq:bc}, with $u(x_j,t^m)$ in place of $u_j^m$. Combining Lemma~\ref{ns:lem:rho} with \eqref{ns:numerov} at time $t^{n+1/2}$ and with $\tfrac12\big(u(\cdot,t^{n+1})+u(\cdot,t^{n})\big)=u(\cdot,t^{n+1/2})+\tfrac18\Delta t^2\,(\partial^2 u/\partial t^2)(\cdot,t^{n+1/2})+\mathcal{O}(\Delta t^4)$, we obtain
\begin{equation}\label{ns:tau}
  \begin{split}
    \theta_i^n=\Delta t^2\bigg(\frac{1}{6}\,\frac{\partial^3 u}{\partial t^3}-\frac{f(u)}{4}\,\frac{\partial^2 u}{\partial t^2}-\frac{f(u)^2}{12}\,\frac{\partial u}{\partial t}-\frac{1}{4}\,\frac{\partial^4 u}{\partial t^2\,\partial x^2}\bigg)+\frac{\Delta x^4}{240}\,\frac{\partial^6u}{\partial x^6}+\mathcal{O}\big(\Delta t^3+\Delta t^2\Delta x^2+\Delta x^6\big)&,
  \end{split}
\end{equation}
with all the terms evaluated at $(x_i,t^n)$. Therefore, the scheme is consistent of order two in time and four in space, and $\theta_i^n=0$ for spatially homogeneous solutions. For $\delta=0$, the coefficient of $\Delta t^2$ reduces to $-\tfrac{1}{12}\,\partial^3 u/\partial t^3$, which corresponds to the truncation error of the trapezoidal rule. The following result establishes the convergence of the NSFD scheme in the maximum norm, with $\bm{U}(t)$ as in Section~\ref{subsec:convergence}.
\begin{theorem}[Convergence]\label{ns:thm:conv}
  Consider the NSFD scheme \eqref{ns:LB} with $\delta > 0$, applied to \eqref{eq:pde}--\eqref{eq:bc}. Let $T<T^*$ and assume that the solution of \eqref{eq:pde}--\eqref{eq:bc} satisfies
  \begin{equation}\label{ns:regularity}
    \frac{\partial^{j+k} u}{\partial t^j\,\partial x^k} \in C([a,b] \times [0,T]),
    \qquad 2j + k \leq 6.
  \end{equation}
  Let $\Delta t=r\,\Delta x^2$ with $1/6\le r<5/6$. Then there exist positive constants $C$ and $\Delta x_0$, independent of $\Delta x$, such that, for all $\Delta x\le \Delta x_0$, condition \eqref{ns:C} holds for $0 \leq t^n \leq T$ and
  \begin{equation}\label{ns:conv}
    \max_{0 \leq t^n \leq T} \|\bm{U}(t^n) - \bm{u}^n\|_\infty \leq C\,\big( \Delta t^2 + \Delta x^4 \big).
  \end{equation}
\end{theorem}
\begin{proof}
  We combine the consistency of the scheme with its stability in the maximum norm, which follows from the sign pattern of $L^n$ under \eqref{ns:C}. Let $U_j^n=u(x_j,t^n)$ and $\varepsilon_j^n=U_j^n-u_j^n$ for $j=0,\dots,N+1$. Then $\varepsilon_0^n=\varepsilon_{N+1}^n=0$, and $\varepsilon_1^n,\dots,\varepsilon_N^n$ are the entries of $\bm{\varepsilon}^n=\bm{U}(t^n)-\bm{u}^n$. We denote by $r(w)=\varphi(\Delta t,w)/\Delta x^2$ the local mesh ratio as a function of $w$, so that $r_j^n = r(u_j^n)$. As in Section~\ref{subsec:convergence}, $C$ is a positive constant independent of $n$ and $\Delta x$, not necessarily the same at each occurrence. We subtract \eqref{ns:scheme} from the same relation for the values $U_j^m$, which holds with the residual $\theta_i^n$, and multiply by $\Delta x^2$. Applying the mean value theorem to $w\mapsto\big(U_j^{n+1}-\Phi_R^{\Delta t}(w)\big)/r(w)$, we obtain the error equation
  \begin{equation}\label{ns:erreq}
    \mathcal{L}^n \varepsilon_i^{n+1}=P\big(\beta_i^n\varepsilon_i^n\big)+\frac{\Delta x^2}{2}\,\delta_x^2\varepsilon_i^n+\Delta x^2\,\theta_i^n, \qquad i=1,\dots,N,
  \end{equation}
  where, for $j=0,\dots,N+1$,
  \begin{equation*}
    \beta_j^n=\frac{1}{r(\xi_j)}\bigg(\frac{1}{1-\zeta_j}
    +\frac{U_j^{n+1}-\Phi_R^{\Delta t}(\xi_j)}{\varphi(\Delta t,\xi_j)}\,\Delta t\,\Big(\frac{1}{1-\zeta_j}-\psi(\zeta_j)\Big)\bigg),
    \qquad \zeta_j=\delta\,\Delta t\,e^{\xi_j},
  \end{equation*}
  and $\xi_j$ lies between $u_j^n$ and $U_j^n$. We argue by induction and assume that $\|\bm{\varepsilon}^k\|_\infty\le\Delta t$ for all $k \leq n$, which holds for $n = 0$. Then $\xi_j$ is bounded independently of $\Delta x$, $\zeta_j=\mathcal{O}(\Delta t)$ and the quotient $(U_j^{n+1}-\Phi_R^{\Delta t}(\xi_j))/\varphi(\Delta t,\xi_j)$ is bounded. Moreover, $0\le(1-\zeta_j)^{-1}-\psi(\zeta_j)=\mathcal{O}(\Delta t)$ by \eqref{ns:psi}. Since $r<5/6$, for $\Delta x$ sufficiently small, condition \eqref{ns:C} holds at the level $n$ and
  \begin{equation*}
    \frac{1}{r(\xi_j)}\;\le\;\beta_j^n\;\le\;\frac{1+C\Delta t}{r_j^n}, \qquad r(\xi_j)\le\frac56 .
  \end{equation*}
  Hence, the right-hand side of \eqref{ns:erreq} is a three-point operator applied to the values $\varepsilon_j^n$, with the non-negative coefficients $\tfrac1{12}\beta_{i\pm1}^n+\tfrac12$ and $\tfrac{10}{12}\beta_i^{n}-1$, whose sum does not exceed $(1+C\Delta t)\,\omega_i^n$, with $\omega_i^n$ in \eqref{ns:omega}. Since $(L^n)^{-1}$ has non-negative entries and the entries of $L^n\bm{1}$ are not smaller than $\omega_i^n \geq 6/5$, we get
  \begin{equation*}
    \|\bm{\varepsilon}^{n+1}\|_\infty\le(1+C\Delta t)\,\|\bm{\varepsilon}^{n}\|_\infty+\max_i\frac{\Delta x^2\,|\theta_i^n|}{\omega_i^n}
    \le(1+C\Delta t)\,\|\bm{\varepsilon}^{n}\|_\infty+\frac{5}{6r}\,\Delta t\,\max_i|\theta_i^n|.
  \end{equation*}
  By \eqref{ns:regularity}, the expansions leading to \eqref{ns:tau}, with the remainders in integral form, give $|\theta_i^n|\le C(\Delta t^2+\Delta x^4)$. The discrete Gronwall lemma then yields $\|\bm{\varepsilon}^{n+1}\|_\infty\le C(\Delta t^2+\Delta x^4)$. For $\Delta x_0$ sufficiently small, the right-hand side does not exceed $\Delta t = r\,\Delta x^2$, which closes the induction and completes the proof.
\end{proof}

\begin{remark}\label{ns:rem:stability}
  Theorem~\ref{ns:thm:conv} does not cover mesh ratios outside the window \eqref{ns:C}. In the heat-equation limit of Remark~\ref{ns:rem:heat} with homogeneous boundary data, the scheme multiplies the component of the numerical solution along the $k$-th eigenvector of $A$ in \eqref{eq:eigdecomp} by
  \begin{equation*}
    G_k=\frac{1+\Delta x^2\lambda_k/12+\Delta t\,\lambda_k/2}{1+\Delta x^2\lambda_k/12-\Delta t\,\lambda_k/2}, \qquad k=1,\dots,N.
  \end{equation*}
  Since $-4<\Delta x^2\lambda_k<0$, we have $|G_k|<1$ for every $r>0$. Hence, in this limit, the window $[1/6, 5/6]$ is not a stability restriction, but only a condition for positivity.
\end{remark}

\section{Numerical experiments}\label{sec5b}

We illustrate the results of Sections~\ref{sec:properties} and~\ref{NSFD} and compare the SPSS and the NSFD schemes in terms of accuracy, qualitative behaviour, numerical blow-up time and computational cost. All simulations are conducted using MATLAB R2025b on an Intel(R) Core(TM) i9-14900KF processor operating at 3200 MHz.

Throughout this section, we consider $[a,b] = [0,1]$ and homogeneous boundary data. In the SPSS scheme, the discrete sine transforms in \eqref{eq:expm_dst} are computed by the fast Fourier transform of the odd extension of the vector. In order to avoid cancellation errors for the small values of the solution near the boundary, the reaction flow \eqref{eq:exact_R} is evaluated as
\begin{equation*}
  \widetilde{\Phi}_R^{\tau}(\widetilde{w}_i^0) = -\texttt{log1p}\big( \texttt{expm1}(-\widetilde{w}_i^0)\,e^{\delta\tau} \big),
\end{equation*}
where \texttt{log1p} and \texttt{expm1} are the MATLAB functions that evaluate $\ln(1+\cdot)$ and $e^{(\cdot)}-1$ accurately for small arguments. In the NSFD scheme, the tridiagonal system \eqref{ns:LB} is solved by the Thomas algorithm, and $\zeta_r$ is computed by the MATLAB function \texttt{fzero}. Outside the window \eqref{ns:C}, the NSFD scheme is applied as in Algorithm~\ref{ns:alg}, with $\zeta_r$ replaced by $1$, beyond which the denominator functions in \eqref{ns:local} are not defined.

The error at the final time $T = t^n$ is measured in the maximum norm with respect to a reference vector $\bm{u}_{\mathrm{ref}} \in \mathbb{R}^N$, and the Experimental Order of Convergence (EOC) is computed as follows
\begin{equation*}
  E(h) = \|\bm{u}_{\mathrm{ref}} - \bm{u}^n\|_\infty,
  \qquad
  \mathrm{EOC} = \log_2\!\left( \frac{E(2h)}{E(h)} \right),
\end{equation*}
where $h$ is the refined stepsize, either $\Delta x$ or $\Delta t$. For the total error, $\bm{u}_{\mathrm{ref}}$ is the Richardson extrapolation $(4\,\bm{u}_{h/2} - \bm{u}_{h})/3$ of the solutions $\bm{u}_{h}$ and $\bm{u}_{h/2}$ at time $T$ of the semi-discrete system \eqref{eq:semidiscrete} with $\Delta x = h = 2^{-12}$ and $\Delta x = h/2$, restricted to the nodes of the coarse grid. The extrapolation removes the leading term of order $h^2$ of the spatial error, which would otherwise be comparable with the error of the NSFD scheme on the finest grids. For the time discretisation error, $\bm{u}_{\mathrm{ref}}$ is the solution at time $T$, on the same grid as the numerical solution, of \eqref{eq:semidiscrete} for the splitting schemes, and of the compact semi-discrete system
\begin{equation*}
  P u_i'(t) = \delta_x^2 u_i(t) + P f(u_i(t)),
  \qquad i = 1, \ldots, N,
\end{equation*}
with zero boundary values, for the NSFD scheme. The latter system is the limit of \eqref{ns:scheme} as $\Delta t \to 0$, since $\varphi_j^n/\Delta t \to 1$. All the semi-discrete systems are solved by the MATLAB solver \texttt{ode15s} with relative and absolute tolerances equal to $10^{-12}$, and errors smaller than $10^{-10}$, which are affected by the accuracy of the reference vectors, are not reported.

\begin{example}[Order of convergence]
\label{test:convergence}
In order to verify Theorems~\ref{thm:convergence} and~\ref{ns:thm:conv} and the role of the boundary correction in \eqref{eq:decomposition}, we fix $T = 0.1$ and consider two initial data. The first one, $u_0(x) = 2x(1-x)$ with $\delta = 4$, satisfies the compatibility conditions entailed by \eqref{eq:regularity} at $t = 0$, since $u_0'' + \delta e^{u_0}$ and its second derivative vanish at $x = 0$ and $x = 1$. Moreover, $T$ is smaller than the lower bound $e^{-M}/\delta \approx 0.152$ of the blow-up time in (\ref{P:react}), with $M = 1/2$. The second one, $u_0(x) = \min\{x, 1-x\}$ with $\delta = 1$, has a corner at $x = 1/2$ and does not satisfy the compatibility conditions, since $u_0'' + \delta e^{u_0} = \delta$ at the boundary.

The SPSS scheme is compared with the NSFD scheme and with the Strang splitting of \eqref{eq:semidiscrete} into the sub-problems obtained from \eqref{eq:subD} and \eqref{eq:subR} by replacing their right-hand sides with $A\,\bm{w}(\tau)$ and $\delta\,e^{\widetilde{w}_i(\tau)}$, whose exact flows are $e^{\tau A}\,\bm{w}^0$ and the componentwise map $\Phi_R^{\tau}(\widetilde{w}_i^0)$ in \eqref{ns:odesol}, respectively. This \emph{plain splitting} differs from the SPSS scheme only in the absence of the boundary correction. The spatial stepsize is refined as $\Delta x = 2^{-p}$ in two regimes. In the first one, $\Delta t = 0.4\,\Delta x$, so that the mesh ratio $r$ grows from $6.4$ to $409.6$ and the NSFD scheme is applied outside the window \eqref{ns:C}. In the second one, $\Delta t = T/\lfloor 2T/\Delta x^2 \rfloor$, for which $r$ is close to $1/2$ and the NSFD scheme satisfies \eqref{ns:C}.

\begin{figure}[htb]
  \centering
  \includegraphics{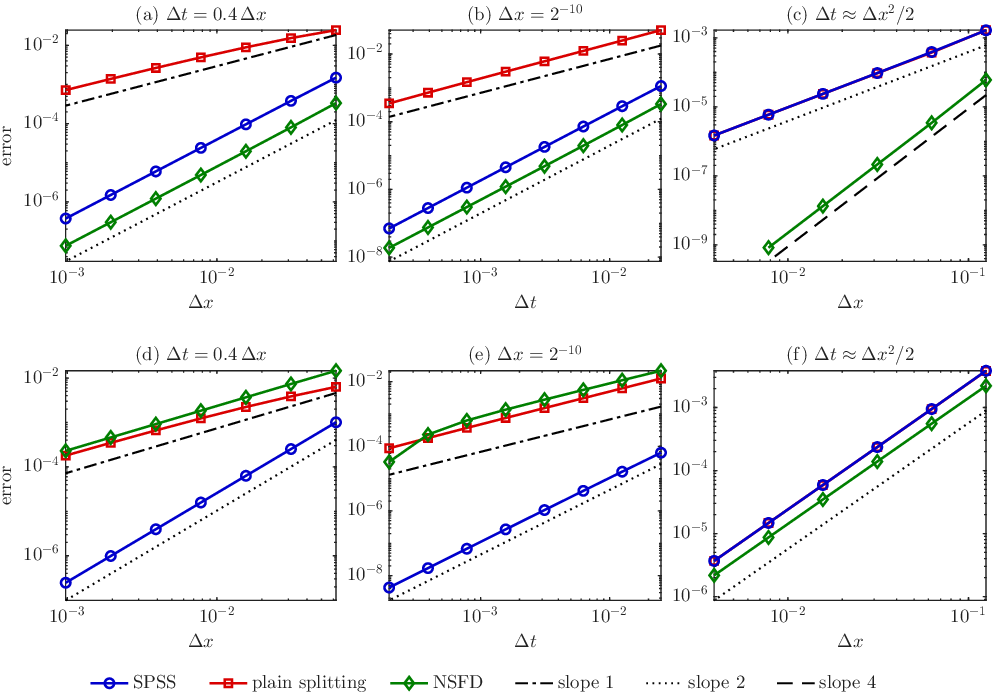}
  \caption{Errors in the maximum norm at $T = 0.1$ of the SPSS scheme, of the plain splitting and of the NSFD scheme (Test~\ref{test:convergence}), for $\delta = 4$ and $u_0(x) = 2x(1-x)$ in (a)--(c) and for $\delta = 1$ and $u_0(x) = \min\{x, 1-x\}$ in (d)--(f). Panels (a) and (d) report the total error for $\Delta t = 0.4\,\Delta x$, panels (b) and (e) the time discretisation error for $\Delta x = 2^{-10}$, panels (c) and (f) the total error for $\Delta t = T/\lfloor 2T/\Delta x^2 \rfloor$. The NSFD scheme satisfies \eqref{ns:C} only in (c) and (f). The dash-dotted, dotted and dashed lines have slopes one, two and four.}
  \label{fig:convergence}
\end{figure}

For the smooth datum, the results of the first regime are reported in the upper part of Table~\ref{tab:conv_A} and in Figure~\ref{fig:convergence}(a). The SPSS scheme converges with order two for all the mesh ratios, whereas the plain splitting is at most first order accurate, which is the order reduction discussed in Section~\ref{sec:splitting}. Although Theorem~\ref{ns:thm:conv} does not apply, the NSFD scheme converges with order two as well, with smaller errors, in agreement with the stability of its heat-equation limit for every mesh ratio (Remark~\ref{ns:rem:stability}). The time discretisation error is isolated in Figure~\ref{fig:convergence}(b), where $\Delta x = 2^{-10}$ and $\Delta t = 0.1 \cdot 2^{-k}$, $k = 2, \ldots, 9$, so that $r$ ranges from $2.05 \cdot 10^{2}$ to $2.62 \cdot 10^{4}$. The error of the SPSS scheme decreases as $\Delta t^2$ independently of $r$, which is the uniformity stated in Theorem~\ref{thm:convergence}. The NSFD scheme is second order accurate in time as well, whereas the plain splitting is first order accurate. In the second regime (Table~\ref{tab:conv_D} and Figure~\ref{fig:convergence}(c)), the NSFD scheme converges with order four, as stated in Theorem~\ref{ns:thm:conv}, and its error on a given grid is smaller than that of the SPSS scheme by several orders of magnitude. The SPSS scheme and the plain splitting are both second order accurate, since the spatial error is dominant and the order reduction of the plain splitting appears only for large mesh ratios.

For the datum with a corner, the results are reported in the lower part of Table~\ref{tab:conv_A} and in Figure~\ref{fig:convergence}(d)--(f). For $\Delta t = 0.4\,\Delta x$, the SPSS scheme still converges with order two, whereas the plain splitting and the NSFD scheme are at most first order accurate. On the finest grid, the error of the NSFD scheme is almost three orders of magnitude larger than that of the SPSS scheme. The same order reduction affects the time discretisation error of the NSFD scheme in Figure~\ref{fig:convergence}(e). This order reduction is consistent with Remark~\ref{ns:rem:stability}, since the factors $G_k$ tend to $-1$ as $r \to \infty$ for $k = 1, \ldots, N$, so that the high-frequency components introduced by the corner are only weakly damped. Conversely, by \eqref{eq:eigdecomp} and \eqref{eq:expm_dst}, the matrix $e^{\Delta t A}$ in the diffusion flow of the SPSS scheme multiplies the $k$-th entry of $V^\top (\bm{w}^0 - \bm{s})$ by $e^{\Delta t\,\lambda_k} \leq e^{-2r}$ for $k \geq (N+1)/2$. In the second regime, the NSFD scheme loses the fourth order of Theorem~\ref{ns:thm:conv}, whose regularity assumptions are not satisfied, and the errors of the three schemes are comparable.

\begin{table}[htb]
\centering
\caption{Total error $E(\Delta x)$ and EOC at $T = 0.1$, with $\Delta t = 0.4\,\Delta x$, for the SPSS scheme, the plain splitting and the NSFD scheme (Test~\ref{test:convergence}). Upper part, $\delta = 4$ and $u_0(x) = 2x(1-x)$. Lower part, $\delta = 1$ and $u_0(x) = \min\{x, 1-x\}$. The NSFD scheme is applied outside the window \eqref{ns:C}.}
\label{tab:conv_A}
\footnotesize
\begin{tabular}{ccc|cc|cc|cc}
\toprule
& & & \multicolumn{2}{c|}{SPSS scheme} & \multicolumn{2}{c|}{Plain splitting} & \multicolumn{2}{c}{NSFD scheme} \\
$\Delta x$ & $\Delta t$ & $r=\frac{\Delta t}{\Delta x^2}$ & Error & EOC & Error & EOC & Error & EOC \\
\midrule
\multicolumn{9}{c}{$\delta = 4$, $u_0(x) = 2x(1-x)$} \\
\midrule
$2^{-4}$ & $2.50 \cdot 10^{-2}$ & $6.40$ & $1.50 \cdot 10^{-3}$ & --- & $2.46 \cdot 10^{-2}$ & --- & $3.35 \cdot 10^{-4}$ & --- \\
$2^{-5}$ & $1.25 \cdot 10^{-2}$ & $12.8$ & $3.81 \cdot 10^{-4}$ & 1.97 & $1.54 \cdot 10^{-2}$ & 0.68 & $8.02 \cdot 10^{-5}$ & 2.06 \\
$2^{-6}$ & $6.25 \cdot 10^{-3}$ & $25.6$ & $9.58 \cdot 10^{-5}$ & 1.99 & $8.92 \cdot 10^{-3}$ & 0.78 & $1.96 \cdot 10^{-5}$ & 2.03 \\
$2^{-7}$ & $3.13 \cdot 10^{-3}$ & $51.2$ & $2.40 \cdot 10^{-5}$ & 2.00 & $4.94 \cdot 10^{-3}$ & 0.85 & $4.86 \cdot 10^{-6}$ & 2.01 \\
$2^{-8}$ & $1.56 \cdot 10^{-3}$ & $102.4$ & $6.00 \cdot 10^{-6}$ & 2.00 & $2.65 \cdot 10^{-3}$ & 0.90 & $1.21 \cdot 10^{-6}$ & 2.01 \\
$2^{-9}$ & $7.81 \cdot 10^{-4}$ & $204.8$ & $1.50 \cdot 10^{-6}$ & 2.00 & $1.39 \cdot 10^{-3}$ & 0.93 & $3.02 \cdot 10^{-7}$ & 2.00 \\
$2^{-10}$ & $3.91 \cdot 10^{-4}$ & $409.6$ & $3.75 \cdot 10^{-7}$ & 2.00 & $7.20 \cdot 10^{-4}$ & 0.95 & $7.53 \cdot 10^{-8}$ & 2.00 \\
\midrule
\multicolumn{9}{c}{$\delta = 1$, $u_0(x) = \min\{x, 1-x\}$} \\
\midrule
$2^{-4}$ & $2.50 \cdot 10^{-2}$ & $6.40$ & $1.01 \cdot 10^{-3}$ & --- & $6.33 \cdot 10^{-3}$ & --- & $1.46 \cdot 10^{-2}$ & --- \\
$2^{-5}$ & $1.25 \cdot 10^{-2}$ & $12.8$ & $2.52 \cdot 10^{-4}$ & 2.00 & $3.86 \cdot 10^{-3}$ & 0.71 & $7.35 \cdot 10^{-3}$ & 0.99 \\
$2^{-6}$ & $6.25 \cdot 10^{-3}$ & $25.6$ & $6.30 \cdot 10^{-5}$ & 2.00 & $2.23 \cdot 10^{-3}$ & 0.79 & $3.68 \cdot 10^{-3}$ & 1.00 \\
$2^{-7}$ & $3.13 \cdot 10^{-3}$ & $51.2$ & $1.58 \cdot 10^{-5}$ & 2.00 & $1.23 \cdot 10^{-3}$ & 0.85 & $1.84 \cdot 10^{-3}$ & 1.00 \\
$2^{-8}$ & $1.56 \cdot 10^{-3}$ & $102.4$ & $3.95 \cdot 10^{-6}$ & 2.00 & $6.62 \cdot 10^{-4}$ & 0.90 & $9.19 \cdot 10^{-4}$ & 1.00 \\
$2^{-9}$ & $7.81 \cdot 10^{-4}$ & $204.8$ & $9.87 \cdot 10^{-7}$ & 2.00 & $3.48 \cdot 10^{-4}$ & 0.93 & $4.60 \cdot 10^{-4}$ & 1.00 \\
$2^{-10}$ & $3.91 \cdot 10^{-4}$ & $409.6$ & $2.47 \cdot 10^{-7}$ & 2.00 & $1.80 \cdot 10^{-4}$ & 0.95 & $2.30 \cdot 10^{-4}$ & 1.00 \\
\bottomrule
\end{tabular}
\end{table}

\begin{table}[htb]
\centering
\caption{Total error $E(\Delta x)$ and EOC at $T = 0.1$ for $\delta = 4$ and $u_0(x) = 2x(1-x)$, with $\Delta t = T/\lfloor 2T/\Delta x^2 \rfloor$, for the SPSS scheme, the plain splitting and the NSFD scheme (Test~\ref{test:convergence}). The NSFD scheme satisfies \eqref{ns:C}.}
\label{tab:conv_D}
\footnotesize
\begin{tabular}{ccc|cc|cc|cc}
\toprule
& & & \multicolumn{2}{c|}{SPSS scheme} & \multicolumn{2}{c|}{Plain splitting} & \multicolumn{2}{c}{NSFD scheme} \\
$\Delta x$ & $\Delta t$ & $r=\frac{\Delta t}{\Delta x^2}$ & Error & EOC & Error & EOC & Error & EOC \\
\midrule
$2^{-3}$ & $8.33 \cdot 10^{-3}$ & $0.533$ & $1.64 \cdot 10^{-3}$ & ---  & $1.67 \cdot 10^{-3}$ & ---  & $5.99 \cdot 10^{-5}$  & ---  \\
$2^{-4}$ & $1.96 \cdot 10^{-3}$ & $0.502$ & $3.86 \cdot 10^{-4}$ & 2.09 & $3.72 \cdot 10^{-4}$ & 2.16 & $3.43 \cdot 10^{-6}$  & 4.13 \\
$2^{-5}$ & $4.90 \cdot 10^{-4}$ & $0.502$ & $9.50 \cdot 10^{-5}$ & 2.02 & $9.41 \cdot 10^{-5}$ & 1.98 & $2.14 \cdot 10^{-7}$  & 4.01 \\
$2^{-6}$ & $1.22 \cdot 10^{-4}$ & $0.500$ & $2.37 \cdot 10^{-5}$ & 2.01 & $2.36 \cdot 10^{-5}$ & 2.00 & $1.33 \cdot 10^{-8}$  & 4.01 \\
$2^{-7}$ & $3.05 \cdot 10^{-5}$ & $0.500$ & $5.91 \cdot 10^{-6}$ & 2.00 & $5.90 \cdot 10^{-6}$ & 2.00 & $8.33 \cdot 10^{-10}$ & 4.00 \\
\bottomrule
\end{tabular}
\end{table}

\end{example}

\begin{example}[Positivity and monotonicity for large mesh ratios]
\label{test:structure}
In order to illustrate Theorems~\ref{thm:positivity} and \ref{thm:monotonicity} and Propositions~\ref{prop:stability} and~\ref{prop:fixedpoint}, we fix $\delta = 1$, $u_0 = 0$, $N = 255$, $\Delta t = 0.05$ and $T = 15$, so that $r \approx 3.28 \cdot 10^{3}$. Since $\delta < \dFK$, the solution of \eqref{eq:pde}--\eqref{eq:bc} exists globally and approaches the minimal steady state. The SPSS scheme is compared with the NSFD scheme, applied outside the window \eqref{ns:C}, and with two variants of the SPSS scheme, in which the exact flow \eqref{eq:exact_D} is replaced by one step of the backward Euler and of the Crank--Nicolson methods applied to \eqref{eq:subD}, which read
\begin{equation*}
  \big( I - \Delta t\,A \big)\,\bm{u}^{**} = \bm{u}^{*} + \delta\,\Delta t\,\bm{1}
  \qquad \text{and} \qquad
  \Big( I - \frac{\Delta t}{2}\,A \Big)\,\bm{u}^{**} = \Big( I + \frac{\Delta t}{2}\,A \Big)\,\bm{u}^{*} + \delta\,\Delta t\,\bm{1},
\end{equation*}
respectively. The reaction half steps are the same in the three splitting schemes. The numerical solutions are compared with the minimal solution $\bar{\bm{u}} \in \mathbb{R}^N$ of $A\,\bar{\bm{u}} + \delta\,\bexp(\bar{\bm{u}}) = \bm{0}$, computed by Newton's method started from $\bm{0}$.

The results are reported in Table~\ref{tab:structure} and in Figure~\ref{fig:structure}. The SPSS scheme preserves positivity, and its numerical solution is non-decreasing in time at all the nodes, as stated in Theorems~\ref{thm:positivity} and~\ref{thm:monotonicity}. Here and for the other schemes, a zero minimum in Table~\ref{tab:structure} is attained only at $t = 0$. The a priori bound \eqref{eq:bound} holds at the $20$ time levels where its right-hand side is finite. From $t^n \approx 4$ on, the time increments vanish in floating point arithmetic, and the numerical solution has reached the fixed point of Proposition~\ref{prop:fixedpoint}. The same qualitative properties are preserved by the backward Euler variant, whose distance from $\bar{\bm{u}}$ is, however, larger by more than one order of magnitude, as a consequence of its first order accuracy.

The Crank--Nicolson variant produces oscillations of period two in time, which are largest at the nodes next to the boundary and grow exponentially (Figure~\ref{fig:structure}(b) and (e)). Its numerical solution takes negative values from $t^n \approx 4.8$ on and, at $t = 12.07$, the conditions \eqref{eq:blowup_criterion} are violated, so that the scheme stops as if the solution blew up, although $\delta < \dFK$. This behaviour is consistent with a linearisation of the scheme. Indeed, the Crank--Nicolson step multiplies the component along the eigenvector of $\lambda_N$ in \eqref{eq:eigdecomp} by a negative factor of modulus $1 - \mathcal{O}(r^{-1})$, whereas the derivative of the reaction flow \eqref{eq:exact_R} with respect to $\widetilde{w}_i^0 \geq 0$ is at least $e^{\delta\tau}$. Hence, the two reaction half steps and the Crank--Nicolson step amplify this component by a factor close to $e^{\delta\Delta t}$, which agrees with the growth rate of the oscillations observed between $t = 5$ and $t = 10$.

The NSFD scheme preserves positivity also outside the window \eqref{ns:C}, but its numerical solution decreases at some node in $292$ of the $300$ time steps. It oscillates with period two as well, with an amplitude that decreases slowly in time (Figure~\ref{fig:structure}(c) and (e)). Therefore, it does not reach a fixed point on $[0,T]$. Nevertheless, its distance from $\bar{\bm{u}}$ at $t = 5$ is the smallest among the four schemes, since its equilibria do not depend on $\Delta t$ (Theorem~\ref{ns:thm:equilibria}).

\begin{table}[htb]
\centering
\caption{Minimum of the numerical solution over all nodes and time levels, number of time steps in which the numerical solution decreases at some node, distance from the minimal discrete steady state $\bar{\bm{u}}$ at $t = 5$ and time at which the scheme stops, for $\delta = 1$, $u_0 = 0$, $N = 255$, $\Delta t = 0.05$ and $T = 15$ (Test~\ref{test:structure}).}
\label{tab:structure}
\footnotesize
\begin{tabular}{lcccc}
\toprule
Scheme & $\min_{n,i} u_i^n$ & Non-monotone steps & $\|\bm{u}^{100} - \bar{\bm{u}}\|_\infty$ & Stopping time \\
\midrule
SPSS scheme              & $0$                    & $0$ of $300$   & $2.59 \cdot 10^{-4}$ & --- \\
Backward Euler variant   & $0$                    & $0$ of $300$   & $4.35 \cdot 10^{-3}$ & --- \\
Crank--Nicolson variant  & $-3.05$                & $235$ of $241$ & $3.94 \cdot 10^{-3}$ & $12.07$ \\
NSFD scheme              & $0$                    & $292$ of $300$ & $2.69 \cdot 10^{-5}$ & --- \\
\bottomrule
\end{tabular}
\end{table}

\begin{figure}[htb]
  \centering
  \includegraphics{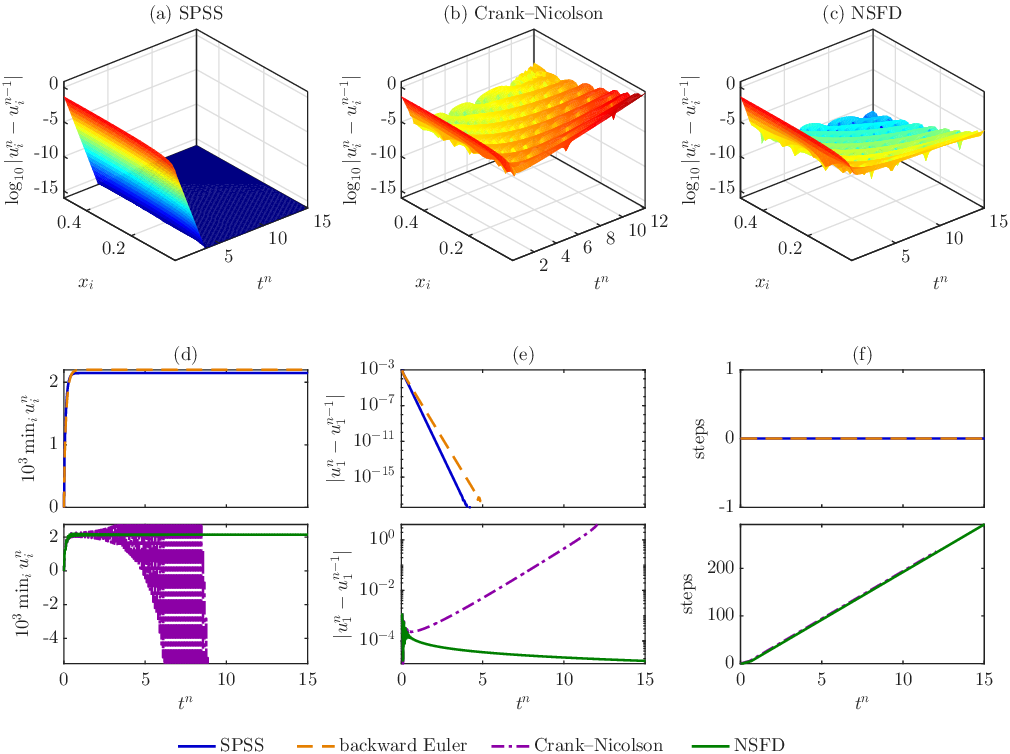}
  \caption{Numerical solutions for $\delta = 1$, $u_0 = 0$, $N = 255$, $\Delta t = 0.05$ and $T = 15$ (Test~\ref{test:structure}). (a)--(c) Logarithm of the time increment $|u_i^n - u_i^{n-1}|$ at the interior nodes of $[0, 1/2]$, cut from below at $10^{-16}$, for the SPSS scheme, the Crank--Nicolson variant and the NSFD scheme. (d) Minimum over the nodes. (e) Time increment at the first interior node. (f) Number of time steps up to $t^n$ in which the numerical solution decreases at some node. In (d)--(f), the upper panels refer to the SPSS scheme and the backward Euler variant, the lower ones to the Crank--Nicolson variant and the NSFD scheme, and the lower panel of (d) is restricted to small values.}
  \label{fig:structure}
\end{figure}
\end{example}

\begin{example}[Numerical blow-up time]
\label{test:blowup}
In order to investigate the numerical blow-up times \eqref{eq:blowup_estimate} and \eqref{ns:Tstar}, we fix $\delta = 5 > \dFK$ and $u_0 = 0$, for which the solution of \eqref{eq:pde}--\eqref{eq:bc} blows up in finite time. Table~\ref{tab:blowup} reports $T^*_h$ of the SPSS scheme for several stepsizes and grids. As $\Delta t$ decreases, the computed values settle at $0.4100$, although not monotonically, since $T^*_h$ depends on the time level at which condition \eqref{eq:blowup_criterion} is first violated. The dependence on the spatial grid is of the order of $2 \cdot 10^{-4}$. For the NSFD scheme, whose stepsize is constrained by \eqref{ns:C}, we set $\Delta t = \Delta x^2/2$. For this stepsize, the blow-up times of the two schemes in Table~\ref{tab:blowup_nsfd} differ by less than $10^{-4}$, and their difference decreases as the grid is refined.

Figure~\ref{fig:blowup} shows the evolution of the numerical solutions for $N = 255$, with $\Delta t = 10^{-4}$ for the SPSS scheme and $\Delta t = \Delta x^2/2$ for the NSFD scheme, for which $T^*_h = 0.41001$ and $T^*_h = 0.41002$, respectively. Both numerical solutions develop a peak at $x = 1/2$, where they reach values close to $10$ at the last computed time level, and their maxima over the nodes differ by less than $10^{-5}$ for $t \leq 0.3$. As $t^n$ approaches $T^*_h$, the difference between these maxima and the blow-up rate $-\ln(\delta\,(T^*_h - t^n))$ of the reaction equation, recalled in Section~\ref{ns:sec:construction}, decreases in the same way for the two schemes (Figure~\ref{fig:blowup}(a)), and it nearly vanishes at the last computed level by \eqref{eq:blowup_estimate} and \eqref{ns:Tstar}. Finally, the a priori bounds \eqref{eq:bound} and \eqref{ns:apriori} hold at all the time levels where their right-hand sides are finite, and both blow up at $t = e^{-M}/\delta = 0.2$, with $M = 0$. Hence, Proposition~\ref{prop:stability} ensures that the SPSS scheme does not stop for $t^n \leq 0.2 - \Delta t$, while the computed blow-up time is about twice as large.

\begin{table}[htb]
\centering
\caption{Numerical blow-up time $T^*_h$ of the SPSS scheme for $\delta = 5$ and $u_0 = 0$, as a function of the stepsize $\Delta t$ and of the number $N$ of interior nodes (Test~\ref{test:blowup}).}
\label{tab:blowup}
\footnotesize
\begin{tabular}{c|cccc}
\toprule
$\Delta t$ & $N = 31$ & $N = 63$ & $N = 127$ & $N = 255$ \\
\midrule
$2.50 \cdot 10^{-2}$ & 0.404880 & 0.404959 & 0.404978 & 0.404983 \\
$6.25 \cdot 10^{-3}$ & 0.408787 & 0.408885 & 0.408909 & 0.408915 \\
$1.56 \cdot 10^{-3}$ & 0.409734 & 0.409852 & 0.409881 & 0.409888 \\
$3.91 \cdot 10^{-4}$ & 0.409812 & 0.409940 & 0.410006 & 0.410018 \\
$9.77 \cdot 10^{-5}$ & 0.409813 & 0.409968 & 0.410001 & 0.410010 \\
$2.44 \cdot 10^{-5}$ & 0.409816 & 0.409968 & 0.410006 & 0.410015 \\
\bottomrule
\end{tabular}
\end{table}

\begin{table}[htb]
\centering
\caption{Numerical blow-up time $T^*_h$ of the NSFD scheme and of the SPSS scheme for $\delta = 5$, $u_0 = 0$ and $\Delta t = \Delta x^2/2$, as a function of the number $N$ of interior nodes (Test~\ref{test:blowup}).}
\label{tab:blowup_nsfd}
\footnotesize
\begin{tabular}{cc|cc}
\toprule
$N$ & $\Delta t$ & NSFD scheme & SPSS scheme \\
\midrule
$31$  & $4.88 \cdot 10^{-4}$ & 0.409867 & 0.409799 \\
$63$  & $1.22 \cdot 10^{-4}$ & 0.410005 & 0.409963 \\
$127$ & $3.05 \cdot 10^{-5}$ & 0.410014 & 0.410006 \\
$255$ & $7.63 \cdot 10^{-6}$ & 0.410018 & 0.410016 \\
\bottomrule
\end{tabular}
\end{table}

\begin{figure}[htb]
  \centering
  \includegraphics{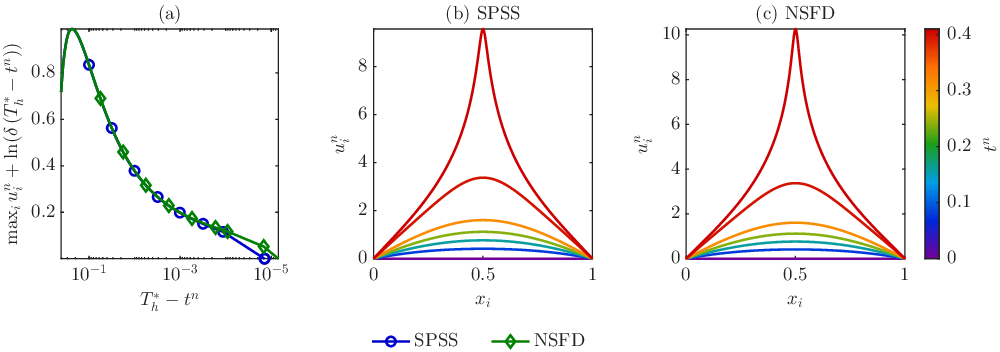}
  \caption{Numerical solutions for $\delta = 5$, $u_0 = 0$ and $N = 255$, up to the numerical blow-up time, for the SPSS scheme with $\Delta t = 10^{-4}$ and the NSFD scheme with $\Delta t = \Delta x^2/2$ (Test~\ref{test:blowup}). (a) Difference $\max_i u_i^n + \ln(\delta\,(T^*_h - t^n))$ between the maximum over the nodes and the blow-up rate of the reaction equation, as a function of the distance $T^*_h - t^n$ from the numerical blow-up time. (b), (c) Profiles at the time levels closest to $t = 0$, $0.08$, $0.16$, $0.24$, $0.32$ and $0.40$ and at the last computed level, with colours given by the colour bar.}
  \label{fig:blowup}
\end{figure}
\end{example}

\begin{example}[Computational cost]
\label{test:cost}
In order to compare the computational cost of the two schemes, Figure~\ref{fig:cost}(a) reports the computing time per step for $\delta = 1$, $u_0 = 0$, $\Delta t = 10^{-3}$ and $T = 0.1$, as a function of $N$, with the NSFD scheme applied outside the window \eqref{ns:C}. Here and below, each computing time is the median of ten runs, preceded by one untimed run. Each step of the SPSS scheme requires two fast Fourier transforms, with cost $\mathcal{O}(N\ln(N))$, and each step of the NSFD scheme the solution of a tridiagonal system, with cost $\mathcal{O}(N)$. Nevertheless, the computing times per step of the two schemes are of the same order for all the values of $N$, and the NSFD scheme is slightly faster for most of them.

The efficiency of the two schemes depends on the regularity of the data and on the stepsizes for which the theory holds. Figure~\ref{fig:cost}(b) and (c) report the error against the computing time for the data and the regimes of Test~\ref{test:convergence}. For the smooth datum, the NSFD scheme with $\Delta t \approx \Delta x^2/2$ attains errors below $10^{-5}$ in the shortest time, thanks to its fourth order in space, while, for the SPSS scheme, $\Delta t = 0.4\,\Delta x$ is more efficient than the parabolic scaling, which requires many more steps for the same spatial error. For the datum with a corner, the SPSS scheme with $\Delta t = 0.4\,\Delta x$ is the most efficient strategy, by more than one order of magnitude in computing time for errors of the order of $10^{-5}$, whereas the NSFD scheme with the same stepsizes is the least efficient, because of its first order accuracy.

\begin{figure}[htb]
  \centering
  \includegraphics{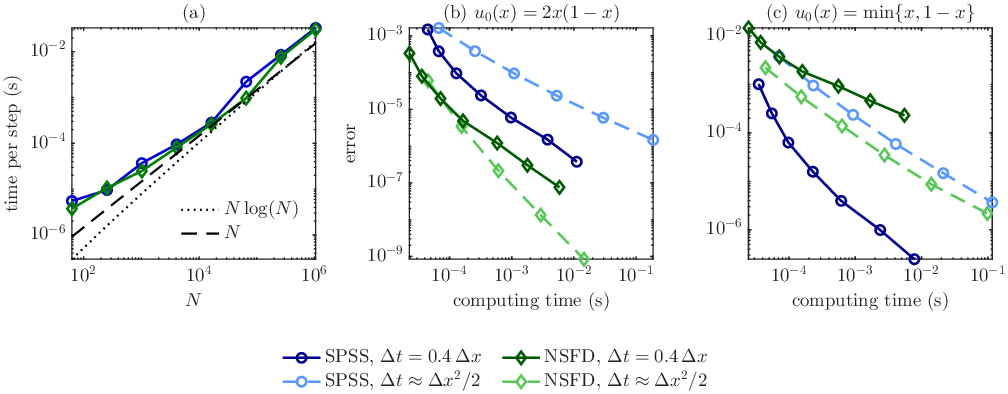}
  \caption{Computational cost of the SPSS and NSFD schemes (Test~\ref{test:cost}). (a) Computing time per step for $\delta = 1$, $u_0 = 0$ and $\Delta t = 10^{-3}$, as a function of the number $N$ of interior nodes. (b), (c) Error in the maximum norm at $T = 0.1$ against the computing time for $\delta = 4$ and $u_0(x) = 2x(1-x)$ and for $\delta = 1$ and $u_0(x) = \min\{x, 1-x\}$, respectively, with $\Delta t = 0.4\,\Delta x$ (dark colours) and $\Delta t = T/\lfloor 2T/\Delta x^2 \rfloor$ (light colours).}
  \label{fig:cost}
\end{figure}
\end{example}


\section{Concluding remarks} \label{sec6}
We have constructed and analysed two structure-preserving schemes for the Frank-Kamenetskii equation with Dirichlet boundary conditions. In the SPSS scheme, the value of the reaction term at zero is moved to the diffusion part, so that both sub-flows are known in closed form and the reaction flow is compatible with the boundary conditions. As a consequence, the scheme preserves positivity and satisfies a discrete comparison principle for every mesh ratio, and it satisfies a second order approximation of the a priori bound given by the reaction dynamics. Its numerical solution started from zero is non-decreasing in time and converges to a fixed point of the scheme whenever it remains bounded. Moreover, the scheme is second order convergent in the maximum norm uniformly with respect to the mesh ratio, since the leading terms of the local errors, which are of second order, do not accumulate.

The compact NSFD scheme combines the exact scheme of the reaction equation with a fourth order compact discretisation of the diffusion term, and requires the solution of one tridiagonal system per step. It reproduces exactly the spatially homogeneous solutions, its equilibria do not depend on $\Delta t$, and it converges with order four in space when the mesh ratio lies in $[1/6, 5/6)$. Within this window, the scheme also preserves positivity and the a priori bound, whereas the comparison principle does not hold in general. For both schemes, the violation of a computable condition on the numerical solution yields an estimate of the blow-up time, and in our experiments the estimates of the two schemes generally agree.

The numerical experiments confirm the orders of convergence and highlight the complementary features of the two schemes. For smooth data and stepsizes in the parabolic scaling, the NSFD scheme is the most accurate and attains small errors in the shortest time. With data of low regularity and large mesh ratios, the SPSS scheme retains its second order, while the NSFD scheme is only first order accurate. When the mesh ratio is large, the numerical solution of the SPSS scheme grows monotonically to a fixed point, whereas the NSFD scheme outside its window and the Crank--Nicolson variant of the splitting oscillate in time, and the latter takes negative values and stops as if the solution blew up.

The present results suggest several extensions. The SPSS scheme could be extended to non-homogeneous boundary data and to rectangular domains in higher dimensions, where the exact diffusion flow can still be computed by fast sine transforms. Moreover, a modification of the splitting along the lines of the balanced splitting of \cite{SpethEtAl2013} could make its fixed points coincide with the steady states of the semi-discrete system. Since the SPSS scheme retains its second order also for data of low regularity, its convergence analysis could be carried out under weaker regularity assumptions. As for the NSFD scheme, an analysis of stability and accuracy outside the window \eqref{ns:C}, where it still converges for smooth data, would remove the coupling between $\Delta t$ and $\Delta x^2$. Finally, the agreement between the numerical blow-up times of the two schemes motivates the analysis of their convergence to the exact one.

\section*{Acknowledgements}
\noindent Yusuf Olatunji Tijani acknowledges the support of the University of the Witwatersrand. Mario Pezzella is a member of the Gruppo Nazionale Calcolo Scientifico--Istituto Nazionale di Alta Matematica (GNCS-INdAM), of the UMI-TAA ``Approximation Theory and Applications'' Research Group, of RITA ``Research ITalian network on Approximation'', and of the SIMAI Activity Groups ANA\&A ``Numerical and Analytical Approximation of Data and Functions with Applications'' and NumPDEs ``Numerics of Partial Differential Equations''.

\section*{Declaration of competing interest}
\noindent{The authors declare that they have no known competing financial interests or personal relationships that could have appeared to influence the work reported in this paper.}

\section*{CRediT authorship contribution statement}
\noindent {Both authors contributed equally to this work. \textbf{Mario Pezzella:} Conceptualization, Methodology, Formal analysis, Software, Validation, Investigation, Visualization, Writing -- original draft, Writing -- review \& editing. \textbf{Yusuf Olatunji Tijani:} Conceptualization, Methodology, Formal analysis, Software, Validation, Investigation, Visualization, Writing -- original draft, Writing -- review \& editing. }

\renewcommand{\baselinestretch}{1.0}
\bibliographystyle{elsarticle-num}
\bibliography{References}

\end{document}